\documentclass[11pt]{article}
\usepackage{amsmath}
\usepackage{amssymb}
\usepackage{amsfonts}
\usepackage{amsthm}
\usepackage{mathrsfs}
\usepackage[all]{xy}
\usepackage{graphicx}
\usepackage{subfigure}
\usepackage{epstopdf}
\usepackage{graphicx}
\usepackage{float}
\usepackage{enumerate}
\usepackage[inline]{enumitem}
\usepackage{indentfirst}
\usepackage{cite}
\usepackage{booktabs}
\newtheorem{Theorem}{Theorem}[section]
\newtheorem{Lemma}[Theorem]{Lemma}      
\newtheorem{Corollary}[Theorem]{Corollary} 
\newtheorem{Remark}[Theorem]{Remark}    
\newtheorem{Proposition}[Theorem]{Proposition} 

\numberwithin{equation}{section}
\allowdisplaybreaks

\def\bl{\begin{Lemma}}
\def\el{\end{Lemma}}
\def\bt{\begin{Theorem}}
\def\et{\end{Theorem}}
\def\be{\begin{equation}}
\def\ee{\end{equation}}
\def\bp{\begin{proof}}
\def\ep{\end{proof}}

\def\ba{\begin{array}{ll}}
\def\ea{\end{array}}
\def\br{\begin{Remark}}
\def\er{\end{Remark}}
\def\bac{\left(\begin{array}{cc}}
\def\eac{\end{array}\right)}
\def\bee{\begin{equation*}}
\def\eee{\end{equation*}}

\def\no{\noindent}

\def\no{\noindent}

\begin{document}

\title{{\bf\Large Exact Hydrodynamic Asymptotics and Nonlinear Cancellation for the Bipolar Vlasov-Poisson-Boltzmann System
}
}

\author{\small Zhong Tan\(^{\text{a}}\), Lingda Xu\(^{\text{b}}\), Shihan Zhao\(^{\text{a}}\)
\\
{\small\(^{\text{a}}\) \textit{School of Mathematical Sciences, Xiamen University, Xiamen 361005, China}}\\
{\small\(^{\text{b}}\) \textit{Hetao Institute of Mathematics and Interdisciplinary Sciences, Shenzhen 518031, China}}
}

\date{}        
\maketitle

\noindent{\bf\small Abstract:} This paper investigates the precise large-time asymptotic behavior of small localized solutions to the three dimensional bipolar Vlasov-Poisson-Boltzmann system. Building on the existing theory of global solutions and optimal decay rates, we further characterize the leading asymptotic behavior by incorporating the electric-field-energy into the hydrodynamic energy mode. Based on this correction and the low-frequency spectral analysis, we obtain the complete leading asymptotic profile consisting of the heat, acoustic, and shear modes, and determine its exact asymptotic \(L^2\)-amplitude. Furthermore, we establish a necessary and sufficient condition for the cancellation of the leading \(t^{-3/4}\) profile and show that the initial electric-field-energy can generate a nontrivial slowly decaying tail.



\section{Introduction}
The bipolar Vlasov-Poisson-Boltzmann (bVPB) system serves to describe the temporal evolution of dilute charged particles (e.g., electrons and ions) when an external magnetic field is not present in \cite{b-1}. The system is explicitly expressed as
\begin{equation}\label{1.1}
\left\{
\begin{aligned}
&\partial_t F_+ + v \cdot \nabla_x F_+ + \nabla_x \Phi \cdot \nabla_v F_+ = Q(F_+, F_+) + Q(F_+, F_-), \\[2mm]
&\partial_t F_- + v \cdot \nabla_x F_- - \nabla_x \Phi \cdot \nabla_v F_- = Q(F_-, F_-) + Q(F_-, F_+),\\[2mm]
&\Delta_x \Phi = \int_{\mathbb{R}^3} (F_+ - F_-) \, \mathrm{d}v,\\[2mm]
&F_+(x, v, 0) = F_{+,0}(x, v), \quad F_-(x, v, 0) = F_{-,0}(x, v),
\end{aligned}
\right.
\end{equation}
where \(F_+ = F_+(t,x,v)\), \(F_- = F_-(t,x,v)\), \((t,x,v)\in\mathbb{R}^{+}\times\mathbb{R}^3\times\mathbb{R}^3\) denote the number density functions for ions and electrons, respectively, while \(\Phi(t,x)\) represents the electric potential. We assume that the initial distribution functions are nonnegative, i.e. $F_{\pm,0}\geq 0$ and \(\Phi(0,x)=\Phi_{0}\). The collision integral \(Q(F, G)\), which characterizes particle interactions via binary collisions as
\begin{equation}\label{1.2}
Q(F, G) = \int_{\mathbb{R}^3} \int_{\mathbb{S}^2} |(v - v_*) \cdot \omega| (F(v')G(v'_*) - F(v)G(v_*)) \, \mathrm{d}v_* \, \mathrm{d}\omega,
\end{equation}
where \(v' = v - [(v - v_*) \cdot \omega]\omega\), \(v'_* = v_* + [(v - v_*) \cdot \omega]\omega\), \(\omega \in \mathbb{S}^2\).

The bipolar Vlasov-Poisson-Boltzmann system has been extensively studied from different perspectives. Existing works have mainly focused on the large-time decay and optimal convergence rates of global solutions, the stability of nonlinear wave patterns such as viscous shock waves and rarefaction waves, and the corresponding fluid limits; see, \cite{3,4,5,6,7,8}. The time-decay behavior of solutions has long been a fundamental issue in the study of kinetic equations. In the whole space, \cite{w-28} employed a pure energy method together with a time-differential inequality to obtain the decay rate \(O(t^{-1/2})\) in the \(L_x^\infty L_v^2\) norm for the single-species Vlasov-Poisson-Boltzmann system, and this result was subsequently extended to the bVPB system in \cite{w-29}. The decay rates obtained in \cite{w-28,w-29}, however, are not optimal. Motivated by \cite{w-12,w-13}, \cite{1} developed a refined energy method based on a family of scaled energy estimates with minimum derivative counts, negative Sobolev estimates, and suitable interpolation arguments, without relying on linear decay analysis. It was shown that the total density component exhibits the optimal algebraic decay behavior of the Boltzmann equation, whereas the disparity between the two species and the self-consistent electric field decay exponentially. On the other hand, approaches combining spectral or Fourier analysis with nonlinear energy estimates have proved effective in deriving optimal decay rates. Under the assumption that the \(L_v^2L_x^1\) norm of the initial perturbation \(f_0\) is sufficiently small, \cite{w-5} proved that the \(L^2\) norm of the solution to the one-species system decays at the optimal rate \(O(t^{-1/4})\), which is slower than the \(O(t^{-3/4})\) decay rate for the Boltzmann equation. For the two-species system, under additional assumptions on the \(L_v^2L_x^1\) norm of \(f_0\) and the \(L_x^1\) norm of \(\nabla_x\Phi_0\), \cite{w-26} established the optimal \(L^2\) decay rate \(O(t^{-3/4})\), which coincides with that of the Boltzmann equation \cite{w-18,w-23}, by combining Kawashima's compensating function method \cite{w-15} with nonlinear energy estimates.

These results show that, at the level of the optimal \(L^2\) decay rate, the bVPB system exhibits the same algebraic behavior as the Boltzmann equation. However, the coincidence of the decay rates does not by itself explain whether the underlying spectral mechanisms are the same. In particular, the presence of the self-consistent electric field and the coupling between the two charged species may substantially modify the low-frequency spectral structure and the distribution of the macroscopic and microscopic modes. It is therefore natural to investigate the spectral structure of the linearized bVPB system and to compare it with that of the linearized Boltzmann operator.

The spectral structure and fluid dynamical limits of the linearized Boltzmann equation were first investigated in \cite{b-8}. For perturbative solutions, Ukai \cite{z-13} employed spectral analysis to establish exponential decay for the Boltzmann equation with hard potentials on the torus. In the whole space, algebraic decay estimates were subsequently obtained in \cite{w-23,b-9} by similar spectral techniques. Building on these results, Zhong \cite{b-5} established the optimal time-decay rates of global solutions in \(\mathbb{R}^3\), showing that the macroscopic density, momentum, and energy decay at the rate \((1+t)^{-3/4}\), whereas the microscopic component decays at the faster rate \((1+t)^{-5/4}\). The low-frequency spectral decomposition of the linearized Boltzmann operator, including its hydrodynamic eigenvalues and the exponentially stable remainder, was further developed in \cite{10}. These results show that the slow large-time behavior of the Boltzmann equation is governed by its low-frequency hydrodynamic modes.

The spectral framework developed for the Boltzmann equation has also been extended to Vlasov-Poisson-Boltzmann type systems. For the bVPB system, a detailed spectral analysis of the linearized equations around a global Maxwellian was carried out in \cite{b-4}. After decomposing the system into the sum and difference components, the sum component is governed by the linearized Boltzmann operator \(B\), whereas the difference component remains coupled to the Poisson equation. This spectral structure leads to two distinct relaxation mechanisms: the electric field and the difference component decay exponentially, while the large-time behavior of the sum component is determined by the low-frequency hydrodynamic modes of \(B\). Consequently, it was proved in \cite{b-4} that the distribution function converges to the global Maxwellian at the optimal rate \((1+t)^{-3/4}\), whereas the electric field decays exponentially. More recently, for the single-species Vlasov-Poisson-Boltzmann system, a norm incorporating the effect of the self-consistent Poisson field was introduced in \cite{b-10}, and a detailed spectral analysis around a global Maxwellian revealed a spectral structure essentially different from that of the Boltzmann equation, leading to the corresponding optimal time-decay rates toward equilibrium.

The preceding results determine the optimal decay rates of the bVPB system, but they do not completely describe its precise large-time asymptotic behavior. At the linear level, the slow dynamics of the sum component are governed by the Boltzmann operator \(B\). In the full nonlinear system, however, this component remains coupled to the charge component through the self-consistent electric field. In particular, even when the initial sum perturbation \(f_{1,0}\) vanishes, a nonzero initial charge perturbation \(f_{2,0}\) may generate an electric field whose energy is transferred, through the nonlinear coupling, to the slowly decaying hydrodynamic modes. Thus, the optimal decay estimate in \cite{b-4} alone does not determine the exact leading asymptotic profile of the nonlinear solution. This leads to the central questions addressed in the present paper: what is the exact leading asymptotic profile of \(f_1(t)\), how does the initial electric-field-energy contribute to this profile, and under what condition does the leading \(t^{-3/4}\) term vanish?

The principal difficulty lies in the macroscopic energy mode. A direct comparison of \(f_1(t)\) with the linearized Boltzmann evolution \(e^{tB}f_{1,0}\) fails to capture the contribution of the self-consistent electric field to the leading-order asymptotics. Indeed, the nonlinear electric coupling contributes to the macroscopic energy balance, so that the coefficient of the leading energy mode is determined not by the particle energy alone, but by the combined particle field energy. This observation motivates the introduction of the corrected initial datum
\[
\tilde f_{1,0}
=
f_{1,0}
+\frac12|\nabla_x\Phi_0|^2\chi_5.
\]
With this correction, the macroscopic electric source terms can be written in spatial divergence form, which allows us to establish
\[
\left\|f_1(t) - e^{tB}\tilde{f}_{1,0}\right\|_{L^2_{x,v}} \leq C\delta^2(1 + t)^{-5/4}.
\]
Therefore, up to a faster decaying nonlinear remainder, the large-time behavior of \(f_1\) is reduced to the spectral analysis of the linearized Boltzmann semigroup. This is the key connection between the nonlinear bVPB system and the asymptotic theory of the Boltzmann operator \(B\). The electric-field-energy correction and the resulting nonlinear comparison constitute the central step of the present analysis.

Combining the above nonlinear comparison with the low-frequency spectral expansion of \(B\), we identify the complete leading profile \(G_{m,p,u}\) whose coefficients are determined by the total mass \(m\), momentum \(p\), and particle-plus-field energy \(u\). We further determine the exact asymptotic amplitude of \(f_1(t)\) and show that the leading \(t^{-3/4}\) profile vanishes precisely when
\[
m = p = u = 0.
\]
In this case, the decay rate improves to \((1 + t)^{-5/4}\). In particular, the relevant energy entering the leading asymptotic profile is not merely the initial particle energy, but the total particle-plus-field energy. Thus, the initial electric field, although itself exponentially decaying, may contribute to the slowly decaying hydrodynamic profile through its energy.

The remainder of this paper is organized as follows. Section 2 reformulates the bVPB system in terms of the sum and difference variables and states the main results. Section 3 recalls the global-in-time estimates and decay properties of the solution and establishes the preliminary estimates needed for the subsequent analysis. Section 4 introduces the electric-field-energy correction, derives the nonlinear estimates, and combines the semigroup comparison with the spectral decomposition of the linearized Boltzmann operator to determine the leading asymptotic profile. Finally, Section 5 establishes the exact large-time asymptotic behavior and characterizes the condition under which the leading profile vanishes.

\no\textbf{Notation.} Let
\begin{equation*}
\hat{f}(\xi, v) = \mathcal{F}f(\xi, v) = 1/(2\pi)^{3/2} \int_{\mathbb{R}^3} f(x, v)e^{-ix \cdot \xi} \, \mathrm{d}x
\end{equation*}
represent the Fourier transform of a function \(f = f(x, v)\) with respect to \(x\), where \(\xi \in \mathbb{R}^3\) denotes the frequency variable.

By introducing the weight function \(w(v) = (1 + |v|^2)^{1/2}\), we define the Sobolev spaces \(H^N\) and \(H^N_w\) as
\begin{equation*}
H^N = \{f \in L^2(\mathbb{R}^3_x \times \mathbb{R}^3_v) \mid \|f\|_{H^N} < \infty\}, \quad H^N_w = \{f \in L^2(\mathbb{R}^3_x \times \mathbb{R}^3_v) \mid \|f\|_{H^N_w} < \infty\},
\end{equation*}
with
\begin{equation*}
\|f\|_{H^N}^{2} = \sum_{|\alpha|+|\beta| \le N} \|\partial_x^\alpha \partial_v^\beta f\|_{L^2(\mathbb{R}^3_x \times \mathbb{R}^3_v)}^{2}, \quad \|f\|_{H^N_w}^{2} = \sum_{|\alpha|+|\beta| \le N} \|w \partial_x^\alpha \partial_v^\beta f\|_{L^2(\mathbb{R}^3_x \times \mathbb{R}^3_v)}^{2}.
\end{equation*}

For \(1 \le p, q \le \infty\), we denote by \(\|\cdot\|_{L^p_x(L^q_v)}\) and \(\|\cdot\|_{L^q_v(L^p_x)}\) the norms of the mixed spaces \(L^p(\mathbb{R}^3_x, L^q(\mathbb{R}^3_v))\) and \(L^q(\mathbb{R}^3_v, L^p(\mathbb{R}^3_x))\), respectively. In particular, for \(1\le q<\infty\), define
\begin{equation*}
\|f\|_{L^2_v(L^q_x)} = \left( \int_{\mathbb{R}^3} \left( \int_{\mathbb{R}^3} |f(x, v)|^q \, \mathrm{d}x \right)^{2/q} \, \mathrm{d}v \right)^{1/2}, \|f\|_{L^1_x(L^2_v)} = \int_{\mathbb{R}^3} \left( \int_{\mathbb{R}^3} |f(x, v)|^2 \, \mathrm{d}v \right)^{1/2} \, \mathrm{d}x,
\end{equation*}
and
\begin{equation*}
\|f\|_{L^1_X(L^2_v)} = \int_{\mathbb{R}^3} (1 + |x|) \left( \int_{\mathbb{R}^3} |f(x, v)|^2 \, \mathrm{d}v \right)^{1/2} \, \mathrm{d}x.
\end{equation*}
Subsequently, \(\|\cdot\|_{L^2_{x,v}}\) and \(\|\cdot\|_{L^2_{\xi,v}}\) stand for the norms of the function spaces \(L^2(\mathbb{R}^3_x \times \mathbb{R}^3_v)\) and \(L^2(\mathbb{R}^3_\xi \times \mathbb{R}^3_v)\), respectively. Likewise, \(\|\cdot\|_{L^2_x}\), \(\|\cdot\|_{L^2_\xi}\) and \(\|\cdot\|_{L^2_v}\) designate the norms of the function spaces \(L^2(\mathbb{R}^3_x)\), \(L^2(\mathbb{R}^3_\xi)\) and \(L^2(\mathbb{R}^3_v)\), respectively. For any integer \(m \ge 1\), the notations \(\|\cdot\|_{H^m}\) and \(\|\cdot\|_{L^2_v(H^m_x)}\) denote the norms in the spaces \(H^m(\mathbb{R}^3_x)\) and \(L^2(\mathbb{R}^3_v, H^m(\mathbb{R}^3_x))\), respectively.

\section{Main results}
In this section, reformulate the bVPB system and present the main results. Now we set $F_{1}=:F_{+}+F_{-}$ and $F_{2}=:F_{+}-F_{-}.$ The Cauchy problem of the bVPB system \eqref{1.1} can be reformulated as
\begin{equation}\label{1.3}
\left\{
\begin{aligned}
&\partial_t F_1 + v \cdot \nabla_x F_1 + \nabla_x \Phi \cdot \nabla_v F_2 = Q(F_1, F_1), \\[2mm]
&\partial_t F_2 + v \cdot \nabla_x F_2 + \nabla_x \Phi \cdot \nabla_v F_1 = Q(F_2, F_1),\\[2mm]
&\Delta_x \Phi = \int_{\mathbb{R}^3} F_2 \, \mathrm{d}v,\\[2mm]
&F_1(x, v, 0) = F_{1,0}(x, v) = F_{+,0} + F_{-,0}, \quad F_2(x, v, 0) = F_{2,0}(x, v) = F_{+,0} - F_{-,0}.
\end{aligned}
\right.
\end{equation}
The bVPB system \eqref{1.1} admits an equilibrium state $(F_1^*, F_2^*, \Phi^*) = (M(v), 0, 0),$ where \(M(v)\) is the normalized Maxwellian given by
$$M = M(v) = \frac{1}{(2\pi)^{3/2}} e^{-|v|^2/2}.$$
Define the perturbations \(f_1(x, v, t)\) and \(f_2(x, v, t)\) by
\begin{equation*}
F_1 = M + \sqrt{M}f_1, \quad F_2 = \sqrt{M}f_2.
\end{equation*}
Then, we reformulate the bVPB system \eqref{1.3} for \(f_1(x, v, t)\) and \(f_2(x, v, t)\) into
\begin{equation}\label{1.5}
\left\{
\begin{aligned}
&\partial_t f_1 + v \cdot \nabla_x f_1 - Lf_1 = \frac{1}{2}(v \cdot \nabla_x \Phi)f_2 - \nabla_x \Phi \cdot \nabla_v f_2 + \Gamma(f_1, f_1):=G_{1}, \\[2mm]
&\partial_t f_2 + v \cdot \nabla_x f_2 - v\sqrt{M} \cdot \nabla_x \Phi - L_1 f_2 = \frac{1}{2}(v \cdot \nabla_x \Phi)f_1 - \nabla_x \Phi \cdot \nabla_v f_1 + \Gamma(f_2, f_1):=G_{2},\\[2mm]
&\Delta_x \Phi = \int_{\mathbb{R}^3} f_2 \sqrt{M} \, \mathrm{d}v,\\[2mm]
&f_1(x, v, 0) = f_{1,0}(x, v) = (F_{1,0} - M)M^{-1/2}, \quad f_2(x, v, 0) = f_{2,0}(x, v) = F_{2,0}M^{-1/2}.
\end{aligned}
\right.
\end{equation}
The operations \(Lf\), \(L_1f\), and \(\Gamma(f, f)\) are defined in \cite{b-2,b-3} by
\begin{align}
&Lf = \frac{1}{\sqrt{M}}[Q(M, \sqrt{M}f) + Q(\sqrt{M}f, M)]=(Kf)(v) - \nu(v)f(v),\label{1.6}\\[2mm]
&L_1f = \frac{1}{\sqrt{M}}Q(\sqrt{M}f, M)= (K_1f)(v) - \nu(v)f(v),\label{1.7}\\[2mm]
&\Gamma(f, g) = \frac{1}{\sqrt{M}}Q(\sqrt{M}f, \sqrt{M}g),\label{1.8}
\end{align}
where
\begin{align*}
\nu(v) &= \int_{\mathbb{R}^3} \int_{\mathbb{S}^2} |(v - v_*) \cdot \omega| M_* \, \mathrm{d}\omega \, \mathrm{d}v_*, \\[2mm]
(Kf)(v) &= \int_{\mathbb{R}^3} \int_{\mathbb{S}^2} |(v - v_*) \cdot \omega| (\sqrt{M'_*} f' + \sqrt{M'} f'_* - \sqrt{M} f_*) \sqrt{M_*} \, \mathrm{d}\omega \, \mathrm{d}v_* \\[2mm]
&= \int_{\mathbb{R}^3} k(v, v_*) f(v_*) \, \mathrm{d}v_*, \\[2mm]
(K_1f)(v) &= \int_{\mathbb{R}^3} \int_{\mathbb{S}^2} |(v - v_*) \cdot \omega| \sqrt{M'_*} \sqrt{M_*} f' \, \mathrm{d}\omega \, \mathrm{d}v_* \\[2mm]
&= \int_{\mathbb{R}^3} k_1(v, v_*) f(v_*) \, \mathrm{d}v_*.
\end{align*}
In this paper, \(\nu(v)\) denotes the collision frequency, while \(K\) and \(K_1\) are self-adjoint compact operators on \(L^2(\mathbb{R}^3_v)\) possessing real symmetric integral kernels \(k(v, v_*)\) and \(k_1(v, v_*)\), respectively. The null space of \(L\), represented as \(N_0\), constitutes a subspace spanned by the orthogonal basis \(\{\chi_j \mid j = 0, 1, \dots, 4\}\) with
\begin{equation}\label{1.9}
\chi_0 = \sqrt{M}, \quad \chi_j = v_j\sqrt{M} \ (j = 1, 2, 3), \quad \chi_4 = \frac{(|v|^2 - 3)}{\sqrt{6}}\sqrt{M},
\end{equation}
and the null space of \(L_1\), represented as \(N_1\), is a subspace spanned by \(\sqrt{M}\). In addition, define $\chi_5 = \dfrac{|v|^2 - 3}{3} \sqrt{M}.$
Define \(L^2(\mathbb{R}^3)\) as the Hilbert space consisting of complex-valued functions \(f(v)\) on \(\mathbb{R}^3\) with
\begin{equation*}
\langle f, g\rangle = \int_{\mathbb{R}^3} f(v)\overline{g(v)} \, \mathrm{d}v, \quad \|f\| = \left( \int_{\mathbb{R}^3} |f(v)|^2 \, \mathrm{d}v \right)^{1/2}.
\end{equation*}
Denote by \(\mathrm{P}_0\) and \(\mathrm{P}_a\) the projection operators mapping \(L^2(\mathbb{R}^3_v)\) onto the subspaces \(N_0\) and \(N_1\), respectively, such that
\begin{align}
&\mathrm{P}_0 f = \sum_{i=0}^4 \langle f, \chi_i\rangle \chi_i, \quad \mathrm{P}_1 = I - \mathrm{P}_0, \label{1.10}\\
&\mathrm{P}_a f = \langle f, \sqrt{M}\rangle \sqrt{M}, \quad \mathrm{P}_b = I - \mathrm{P}_a. \label{1.11}
\end{align}
And \(L\) and \(L_1\) have local coercivity. There exists a constant \(\mu > 0\) satisfying
\begin{align}
& \langle Lf, f\rangle \le -\mu \|\mathrm{P}_1 f\|^2, \quad f \in D(L), \label{1.12}\\
& \langle L_1 f, f\rangle \le -\mu \|\mathrm{P}_b f\|^2, \quad f \in D(L_1),\label{1.13}
\end{align}
where
\begin{equation*}
D(L) = D(L_1) = \{f \in L^2(\mathbb{R}^3) \mid \nu(v)f \in L^2(\mathbb{R}^3)\}.
\end{equation*}
Additionally, \(\nu\) satisfies
\begin{equation}\label{1.14}
\nu_0(1 + |v|) \le \nu(v) \le \nu_1(1 + |v|).
\end{equation}
Without the loss of generality, we assume in this paper that \(\nu(0) \ge \nu_0 \ge \mu > 0\).

From \cite{b-4}, we have the linearized bVPB
\begin{equation}\label{1.15}
\left\{
\begin{aligned}
&\partial_t f_1 = B f_1, \quad f_1(x, v, 0) = f_{1,0}(x, v), \\[2mm]
&\partial_t f_2 = B_{1} f_2, \quad f_2(x, v, 0) = f_{2,0}(x, v),\\[2mm]
\end{aligned}
\right.
\end{equation}
where
\begin{align*}
& B f_1 = L f_1 - (v \cdot \nabla_x) f_1, \\
& B_{1} f_2 = L_1 f_2 - (v \cdot \nabla_x) f_2 - v\sqrt{M} \cdot \nabla_x (-\Delta_x)^{-1} \int_{\mathbb{R}^3} f_2 \sqrt{M} \, \mathrm{d}v.
\end{align*}
Then taking the Fourier transform of \eqref{1.15} with respect to $x$, we obtain
\begin{equation}\label{1.16}
\left\{
\begin{aligned}
&\partial_t \hat{f}_1 = \hat{B}(\xi) \hat{f}_1, \quad \hat{f}_{1}(0, \xi, v) = \hat{f}_{1,0}(\xi, v),\\[2mm]
&\partial_t \hat{f}_2 = \hat{B_{1}}(\xi) \hat{f}_2, \quad \hat{f}_{2}(0, \xi, v) = \hat{f}_{2,0}(\xi, v),\\[2mm]
\end{aligned}
\right.
\end{equation}
where $t>0$, $(\xi, v) \in \mathbb{R}^3_\xi \times \mathbb{R}^3_v$. The operators $\hat{B}(\xi)$ and $\hat{B_{1}}(\xi)$ are given by
\begin{equation*}
\hat{B}(\xi) = L - \mathrm{i}(v \cdot \xi), \quad \hat{B_{1}}(\xi) = L_1 - \mathrm{i}(v \cdot \xi) - \frac{\mathrm{i}(v \cdot \xi)}{|\xi|^2} P_{d}
\end{equation*}
with $$P_d f = \sqrt{M} \int_{\mathbb{R}^3} f \sqrt{M} \, \mathrm{d}v, \quad f \in L^2(\mathbb{R}^3).$$

The spectral structure and decay properties of the operator \(\hat{B}(\xi)\) have been well studied for the linearized Boltzmann equation in \cite{b-5}. The following lemma gives the precise spectral structure of \(\hat{B}(\xi)\) at low frequency.

\begin{Lemma}(\cite{b-5})\label{L1.1}
There exists a constant \(r_0 > 0\) so that the spectrum \(\lambda \in \sigma(\hat{B}(\xi)) \subset \mathbb{C}\) for \(\xi = s\omega\) with \(s = |\xi| \le r_0\) and \(\omega \in \mathbb{S}^2\) consists of five points \(\{\lambda_j(s), j = -1, 0, 1, 2, 3\}\) on the domain \(\mathrm{Re}\lambda > -\mu/2\). The spectrum \(\lambda_j(s)\) and the corresponding eigenfunction \(\psi_j(s, \omega)\) are \(\mathbb{C}^\infty\) functions of \(s\) for \(s \le r_0\). In particular, the eigenvalues admit the following asymptotical expansion for \(s \le r_0\),
\begin{equation}\label{1.17}
\left\{
\begin{aligned}
\lambda_{\pm 1}(s) &= \lambda_{\pm 1}^{(2)}(s) + O(s^3), \\[2mm]
\lambda_0(s) &= \lambda_0^{(2)}(s) + O(s^3), \\[2mm]
\lambda_j(s) &= \lambda_j^{(2)}(s)+ O(s^3), \quad j = 2, 3,
\end{aligned}
\right.
\end{equation}
where
\begin{equation}\label{1.18}
\left\{
\begin{aligned}
&\lambda_{\pm 1}^{(2)}(s) = \pm i \sqrt{\frac{5}{3}} s - a_{\pm 1} s^2, \quad \lambda_0^{(2)}(s) = -a_0 s^2, \quad \lambda_2^{(2)}(s) = \lambda_3^{(2)}(s) = -a_2 s^2,\\[2mm]
&a_{\pm 1} = -\frac{1}{5}(L^{-1}P_1(v_1\chi_4), v_1\chi_4) - \frac{1}{2}(L^{-1}P_1(v_1\chi_1), v_1\chi_1)>0, \\[2mm]
&a_0 = -\frac{3}{5}(L^{-1}P_1(v_1\chi_4), v_1\chi_4)>0, \quad a_2 = a_3 = -(L^{-1}P_1(v_1\chi_2), v_1\chi_2)>0.
\end{aligned}
\right.
\end{equation}
The eigenfunctions are orthogonal each other and satisfy
\begin{equation}\label{1.19}
\left\{
\begin{aligned}
&(\psi_j(s, \omega), \overline{\psi_k(s, \omega)}) = \delta_{jk}, \quad j, k = -1, 0, 1, 2, 3, \\
&\psi_j(s, \omega) = \psi_{j,0}(\omega) + \psi_{j,1}(\omega)s + O(s^2), \quad |s| \le r_0,
\end{aligned}
\right.
\end{equation}
where the coefficients \(\psi_{j,n}\) are given as
\begin{equation}\label{1.20}
\left\{
\begin{aligned}
\psi_{0,0} &= \sqrt{\frac{2}{5}}\sqrt{M} - \sqrt{\frac{3}{5}}\chi_4, \quad P_1(\psi_{0,1}) = \mathrm{i}L^{-1}P_1(v \cdot \omega)\psi_{0,0}, \\
\psi_{\pm 1,0} &= \sqrt{\frac{3}{10}}\sqrt{M} \mp \frac{\sqrt{2}}{2}(v \cdot \omega)\sqrt{M} + \sqrt{\frac{1}{5}}\chi_4, \quad P_1(\psi_{\pm 1,1}) = \mathrm{i}L^{-1}P_1(v \cdot \omega)\psi_{\pm 1,0}, \\
\psi_{j,0} &= (v \cdot W^j)\sqrt{M}, \quad P_1(\psi_{j,1}) = \mathrm{i}L^{-1}P_1(v \cdot \omega)(v \cdot W^j)\sqrt{M}, \quad j = 2, 3,
\end{aligned}
\right.
\end{equation}
and \(W^j\) \((j = 2, 3)\) are orthonormal vectors satisfying \(W^j \cdot \omega = 0\).
\end{Lemma}

Based on these results, we further investigate the precise large-time asymptotic behavior of the nonlinear bVPB system. In particular, we identify the leading asymptotic profile of \(f_1\) and reveal the contribution of the electric field to its long-time behavior. Let
\begin{equation}\label{1.20+}
G_{m,p,u}(t, x, v) := \mathcal{F}_x^{-1} \left[ \sum_{j=-1}^{3} e^{t\lambda_j^{(2)}(s)} \left\langle \widehat{P_0 \tilde{f}_{1,0}}(0), \overline{\psi_j(0, \omega)} \right\rangle \psi_j(0, \omega) \right](x, v).
\end{equation}
The parameters \(m\), \(p\), and \(u\) are given by
\[
m = \int_{\mathbb{R}_{x}^{3}}\int_{\mathbb{R}_{v}^{3}} f_{1,0} \sqrt{M} \, \mathrm{d}v \, \mathrm{d}x, \qquad p = \int_{\mathbb{R}_{x}^{3}}\int_{\mathbb{R}_{v}^{3}} v f_{1,0} \sqrt{M} \, \mathrm{d}v \, \mathrm{d}x,
\]
and
\[
u = \frac{1}{2} \int_{\mathbb{R}_{x}^{3}}\int_{\mathbb{R}_{v}^{3}} |v|^2 f_{1,0} \sqrt{M} \, \mathrm{d}v \, \mathrm{d}x + \frac{1}{2} \int |\nabla_x \Phi_0|^2 \, \mathrm{d}x.
\]
Thus, \(G_{m,p,u}\) is completely determined by the total mass, momentum, and particle-field-energy of the initial perturbation. Its explicit decomposition into the heat, acoustic, and shear modes will be derived in Section 5.

\bt\label{TT1.2}
Assume that \(N \ge 4\) and the initial data \((f_{1,0}, f_{2,0})\in H_w^{N} \cap L_{X}^1(L_{v}^{2}) \) with
\begin{equation}\label{1.21}
\|(f_{1,0}, f_{2,0})\|_{H_w^{N}} + \|(f_{1,0}, f_{2,0})\|_{L_{X}^1(L_{v}^{2})} \le \delta, \quad \int_{\mathbb{R}^3_x} \int_{\mathbb{R}^3_v} f_{2,0}(x, v) \sqrt{M(v)} \, \mathrm{d}v \, \mathrm{d}x = 0,
\end{equation}
where \(\delta > 0\) is a sufficiently small constant. Let \((f_1, f_2, \Phi)(t, x, v)\) be the corresponding global solution to the Cauchy problem \eqref{1.5}. The solution satisfies
\begin{equation}\label{1.22}
\left\| f_1(t) - e^{tB} \left( f_{1,0} + \frac{1}{2} |\nabla_x \Phi_0|^2 \chi_5 \right) \right\|_{L^2_{x,v}} \le C\delta^2(1 + t)^{-5/4}, \quad t \ge 0.
\end{equation}
Furthermore, the leading large-time profile of \(f_1\) is given by \(G_{m,p,u}(t)\) defined in \eqref{1.20+}, and
\begin{equation}\label{1.23}
\| f_1(t) - G_{m,p,u}(t) \|_{L^2_{x,v}} \le C\delta(1 + t)^{-5/4}, \quad t \ge 1,
\end{equation}
In addition, the estimates
\begin{equation}\label{1.24}
\| f_2(t) \|_{H^1_x(L^2_v)} + \| \nabla_x \Phi(t) \|_{H^2_x} + \| \nabla_x \partial_t \Phi(t) \|_{L^2_x} \le C\delta e^{-ct}, \quad t \ge 0,
\end{equation}
and
\begin{equation}\label{1.25}
\sup_{t \ge 0} \| \Phi(t) \|_{L^2_x} \le C\delta
\end{equation}
hold. Here \(c > 0\) and \(C > 0\) are constants.
\et

\bt\label{T1.3}
Under the assumptions of Theorem \ref{TT1.2}, the solution \(f_1\) admits
\begin{equation}\label{1.26}
\begin{aligned}
\lim_{t \to \infty} t^{3/2} \|f_1(t)\|^2_{L^2_{x,v}} &= \lim_{t \to \infty} t^{3/2} \|G_{m,p,u}(t)\|^2_{L^2_{x,v}} \\
&= \frac{(2u - 5m)^2}{10} (8\pi a_0)^{-3/2} + \left( \frac{4u^2}{15} + \frac{|p|^2}{3} \right) (8\pi a_1)^{-3/2} + \frac{2|p|^2}{3} (8\pi a_2)^{-3/2} \\
&:= \mathcal{Q}(m, p, u).
\end{aligned}
\end{equation}
In particular, the leading \(t^{-3/4}\) asymptotic term vanishes precisely when
\[
m = 0, \qquad p = 0, \qquad u = 0.
\]
In this case, the leading profile \(G_{m,p,u}\) vanishes identically, and the decay of \(f_1\) improves to
\begin{equation}\label{1.27}
\|f_1(t)\|_{L^2_{x,v}} \leq C\delta(1+t)^{-5/4}, \qquad t \geq 1.
\end{equation}
\et

Theorem \ref{T1.3} determines the exact large-time asymptotic behavior of \(f_1\). To isolate the diffusive contribution of the leading profile, we project \(f_1\) onto the heat mode \(q_h\). By the orthogonality of the hydrodynamic modes, this projection extracts the heat component of \(G_{m,p,u}\), yielding an explicit Gaussian profile in the physical space.

\begin{Corollary}[Scalar heat profile]\label{C1.4}
Under the assumptions of Theorem \ref{TT1.2}, it holds that
\[
\left\| \langle f_1(t, x), q_h \rangle - \frac{2u - 5m}{\sqrt{10}} H_{a_0}(t, x) \right\|_{L^2_x} \leq C\delta(1+t)^{-5/4}, \qquad t \geq 1,
\]
\textit{where}
\[
q_h = \frac{|v|^2 - 5}{\sqrt{10}}\sqrt{M}, \quad H_{a_0}(t, x) = (4\pi a_0 t)^{-3/2} \exp \left( -\frac{|x|^2}{4a_0 t} \right).
\]
\end{Corollary}

\begin{Remark}
The global existence and uniqueness of small solutions to the bipolar Vlasov-Poisson-Boltzmann system have already been established in [\citen{b-4}, Theorem 2.3]. In particular, the result in \cite{b-4} applies to initial perturbations sufficiently small in \(H^N_w \cap L^2_v(L^1_x)\) for \(N \ge 4\). By Minkowski's inequality, we have
\begin{equation}\label{1.28}
\|f\|_{L^2_v(L^1_x)} \le \|f\|_{L^1_x(L^2_v)} \le \|f\|_{L_X^1(L^2_v)}.
\end{equation}
For \(\delta > 0\) sufficiently small, the initial data in Theorem \ref{TT1.2} satisfy the smallness assumptions of [\citen{b-4}, Theorem 2.3], and therefore the corresponding unique global solution exists.
\end{Remark}

\begin{Remark}
The cancellation criterion in Theorem \ref{T1.3} can be realized by nonnegative initial distributions. Let
\[
\zeta \in C_c^\infty(\mathbb{R}^3), \qquad \int_{\mathbb{R}^3} \zeta(x) \, dx = 0, \qquad \zeta \not\equiv 0,
\]
and define
\[
\Delta_x \Phi_0 = 2\eta \zeta, \qquad \mathcal{E}_0 = \frac{1}{2} \int_{\mathbb{R}^3} |\nabla_x \Phi_0|^2 \, dx.
\]
For \(0 \leq \alpha \leq 1\), set
\[
T_\alpha(x) = 1 - \frac{\alpha}{3} |\nabla_x \Phi_0(x)|^2, \qquad F_{\pm,0}^{(\alpha)} = \left( \frac{1}{2} \pm \eta \zeta(x) \right) M_{T_\alpha(x)}(v).
\]
For sufficiently small \(\eta > 0\), these initial data are nonnegative and satisfy the assumptions of Theorem \ref{TT1.2}. They have the same initial charge distribution and electric field for every \(\alpha\), whereas
\[
m = 0, \qquad p = 0, \qquad u = (1 - \alpha)\mathcal{E}_0.
\]
Hence, when \(\alpha = 0\), one has \(f_{1,0}^{(0)} = 0\) and \(u = \mathcal{E}_0 > 0\), so Theorems \ref{TT1.2} and \ref{T1.3} imply that the initial electric-field energy generates a nonzero \(t^{-3/4}\) leading profile. In contrast, when \(\alpha = 1\), one has \(m = p = u = 0\), and the leading profile vanishes, with
\[
\left\| f_1^{(1)}(t) \right\|_{L^2_{x,v}} \leq C_\zeta \eta^2 (1 + t)^{-5/4}.
\]
Thus, initial data with the same charge distribution and electric field may exhibit different leading asymptotic behavior, depending on the balance between the particle energy and the initial electric-field-energy.
\end{Remark}

\section{Preliminary Estimates}
In this section, we recall the global-in-time estimates and decay properties of the solution that will be used throughout the subsequent analysis. We then establish several auxiliary estimates for the nonlinear terms and the electric field in preparation for the refined large-time asymptotic analysis.

\begin{Proposition}\label{L2.1}
Assume that the initial data
\begin{equation*}
(f_{1,0}, f_{2,0})\in H_w^{N} \cap L_{X}^1(L_{v}^{2}) , \quad N \ge 4, \quad \|(f_{1,0}, f_{2,0})\|_{H_w^{N} \cap L_{X}^1(L_{v}^{2})} \le \delta, \quad \delta >0,
\end{equation*}
for $\delta$ small enough. The corresponding global solution \((f_1, f_2, \Phi)\) for system \eqref{1.5} satisfies
\begin{equation}\label{2.1}
\sup_{t \ge 0} \|(f_1, f_2)(t)\|_{H^N_w} \le C\delta.
\end{equation}
Moreover, the macroscopic and microscopic components of \(f_1\) satisfy
\begin{equation}\label{2.2}
\|P_{0} f_1(t)\|_{L^2_{x,v}} \le C\delta(1 + t)^{-3/4},
\end{equation}
and
\begin{equation}\label{2.3}
\|P_{1} f_1(t)\|_{H^N_w} + \|\nabla_x P_{0} f_1(t)\|_{H^{N-1}_x (L^2_v)} \le C\delta(1 + t)^{-5/4}.
\end{equation}
The $f_{2}$ and $\nabla_x \Phi$ decay exponentially in time as
\begin{equation}\label{2.4}
\|f_2(t)\|_{H^1_x (L^2_v)} + \|\nabla_x \Phi(t)\|_{H^1_x} \le C\delta e^{-ct}, \qquad t \ge 0,
\end{equation}
where \(c > 0\) and \(C > 0\) are constants.
\end{Proposition}
\begin{proof}
By \eqref{1.28}, the assumptions of Theorem \ref{TT1.2} imply the smallness conditions required in \textup{[\citen{b-4}, Theorems 2.3]}. The uniform \(H^N_w\) bound follows from the energy inequality in \textup{[\citen{b-4}, Lemma 4.5]}, while the decay estimates for \(P_0 f_1\), \(P_1 f_1\), \(f_2\), and $\nabla_x \Phi$ follow from \textup{[\citen{b-4}, Theorems 4.6-4.7]}. This completes the proof.
\end{proof}

\begin{Lemma}[\cite{b-6,b-7}] \label{L2.2}
For the hard sphere collision kernel, it holds that
\begin{equation*}
\|\nu^k \partial^\beta_v \Gamma(f,g)\|_{L^2_v}
\leq C \sum_{\beta_1+\beta_2\leq\beta} \left(\|\partial^{\beta_1}_v f\|_{L^2_v} \|\nu^{k+1} \partial^{\beta_2}_v g\|_{L^2_v} + \|\nu^{k+1} \partial^{\beta_1}_v f\|_{L^2_v} \|\partial^{\beta_2}_v g\|_{L^2_v}\right),
\end{equation*}
for \(k \geq -1\).
\end{Lemma}

\begin{Lemma}\label{L2.3}
Assume that the initial data
\begin{equation*}
(f_{1,0}, f_{2,0})\in H_w^{N} \cap L_{X}^1(L_{v}^{2}) , \quad N \ge 4, \quad \|(f_{1,0}, f_{2,0})\|_{H_w^{N} \cap L_{X}^1(L_{v}^{2})} \le \delta, \quad \delta >0,
\end{equation*}
for $\delta$ small enough. There exists a constant \(C>0\) such that, for any suitable functions \(f = f(x,v)\) and \(g = g(x,v)\),
\begin{equation}\label{2.5}
\|\Gamma(f,g)\|_{L_x^{1}(L_{v}^{2})} \leq C \left( \|f\|_{L^2_{x,v}} \|wg\|_{L^2_{x,v}} + \|wf\|_{L^2_{x,v}} \|g\|_{L^2_{x,v}} \right),
\end{equation}
and
\begin{equation}\label{2.6}
\|\Gamma(f,g)\|_{L^2_{x,v}} \leq C \left( \|f\|_{L^\infty_x(L^2_v)} \|wg\|_{L^2_{x,v}} + \|wf\|_{L^\infty_x(L^2_v)} \|g\|_{L^2_{x,v}} \right).
\end{equation}
In particular, the solution \(f_1\) satisfies
\begin{equation}\label{2.7}
\|\Gamma(f_1,f_1)(t)\|_{L_x^{1}(L_{v}^{2})} + \|\Gamma(f_1,f_1)(t)\|_{L^2_{x,v}} \leq C\delta^2(1+t)^{-3/2}, \qquad t \geq 0.
\end{equation}
\end{Lemma}
\begin{proof}
Applying Lemma \ref{L2.2} pointwise in \(x\) and then using the Cauchy-Schwarz inequality in \(x\), we obtain \eqref{2.5}.
Similarly, Lemma \ref{L2.2} together with the Sobolev embedding yields \eqref{2.6}. Applying these estimates to \(f = g = f_1(t)\) and using Proposition \ref{L2.1} give \eqref{2.7}.
\end{proof}

\begin{Lemma}\label{L2.4}
Assume that the initial data
\begin{equation*}
(f_{1,0}, f_{2,0})\in H_w^{N} \cap L_{X}^1(L_{v}^{2}) , \quad N \ge 4, \quad \|(f_{1,0}, f_{2,0})\|_{H_w^{N} \cap L_{X}^1(L_{v}^{2})} \le \delta, \quad \delta >0,
\end{equation*}
for $\delta$ small enough. The nonlinear term \(G_2\) satisfies
\begin{equation}\label{2.8}
\left\langle G_2, \sqrt{M} \right\rangle = 0,
\end{equation}
and
\begin{equation}\label{2.9}
\|G_2(t)\|_{L^1_x(L^2_v)} + \|G_2(t)\|_{L^2_{x,v}} \leq C\delta^2, \qquad t \geq 0.
\end{equation}
\end{Lemma}
\begin{proof}
The conservation of mass for the Boltzmann collision operator yields
\begin{align*}
\left\langle G_2, \sqrt{M} \right\rangle_v
&= \left\langle \Gamma(f_2, f_1) + \frac{1}{2}(v \cdot \nabla_x \Phi) f_1 - \nabla_x \Phi \cdot \nabla_v f_1, \sqrt{M} \right\rangle \\[2mm]
&= \left\langle \Gamma(f_2, f_1), \sqrt{M} \right\rangle + \left\langle \frac{1}{2}(v \cdot \nabla_x \Phi) f_1 - \nabla_x \Phi \cdot \nabla_v f_1, \sqrt{M} \right\rangle \\[2mm]
&= - \int_{\mathbb{R}^3_v} \nabla_x \Phi \cdot \nabla_v (\sqrt{M} f_1) \, \mathrm{d}v \\[2mm]
&= 0.
\end{align*}
Using Proposition \ref{L2.1} and Lemma \ref{L2.3}, we have
\begin{equation*}
\begin{aligned}
\|G_2(t)\|_{L^1_x(L^2_v)} &\leq C \|\Gamma(f_2, f_1)(t)\|_{L^1_x(L^2_v)} \\
&\quad + C \|\nabla_x \Phi(t)\|_{L^2_x} \left( \|\nabla_v f_1(t)\|_{L^2_{x,v}} + \|v f_1(t)\|_{L^2_{x,v}} \right) \leq C\delta^2,
\end{aligned}
\end{equation*}
while
\begin{equation*}
\begin{aligned}
\|G_2(t)\|_{L^2_{x,v}} &\leq C \|\Gamma(f_2, f_1)(t)\|_{L^2_{x,v}} \\
&\quad + C \|\nabla_x \Phi(t)\|_{L^\infty_x} \left( \|\nabla_v f_1(t)\|_{L^2_{x,v}} + \|v f_1(t)\|_{L^2_{x,v}} \right) \leq C\delta^2.
\end{aligned}
\end{equation*}
\end{proof}

\begin{Lemma}\label{L2.5}
Under the assumptions of Theorem \ref{TT1.2}, there exists constant \(C>0\) such that
\begin{equation}\label{2.10}
\|\Phi_0\|_{L^2_x} + \|\Phi_0\|_{L^\infty_x} + \|\nabla_x \Phi_0\|_{L^2_x} \leq C\delta
\end{equation}
and
\begin{equation}\label{2.11}
\left\|\frac{1}{2}|\nabla_x \Phi_0|^2 \chi_5\right\|_{L^1_X(L^2_v)} + \left\|\frac{1}{2}|\nabla_x \Phi_0|^2 \chi_5\right\|_{L^2_{x,v}} \leq C\delta^2.
\end{equation}
\end{Lemma}
\begin{proof}
From
\[
\Delta_x \Phi_0 = \int_{\mathbb{R}^3_v} f_{2,0}(x,v) \sqrt{M(v)} \, \mathrm{d}v,
\]
it follows that
\begin{equation}\label{2.12}
\widehat{\Phi}_0(\xi) = -\frac{1}{|\xi|^2} \int_{\mathbb{R}^3_v} \hat{f}_{2,0}(\xi,v) \sqrt{M(v)} \, \mathrm{d}v.
\end{equation}
Since
\[
\int_{\mathbb{R}^3_x} \int_{\mathbb{R}^3_v} f_{2,0}(x,v) \sqrt{M(v)} \, \mathrm{d}v \, \mathrm{d}x = 0,
\]
it follows that
\[
\int_{\mathbb{R}^3_v} \hat{f}_{2,0}(\xi,v) \sqrt{M(v)} \, \mathrm{d}v = (2\pi)^{-\frac{3}{2}}\int_{\mathbb{R}^3_x} \int_{\mathbb{R}^3_v} (e^{-ix\cdot\xi} - 1) f_{2,0}(x,v) \sqrt{M(v)} \, \mathrm{d}v \, \mathrm{d}x.
\]
Given
\[
|e^{-ix\cdot\xi} - 1| \leq |x||\xi|,
\]
we arrive at
\begin{equation}\label{2.13}
\left| \int_{\mathbb{R}^3_v} \hat{f}_{2,0}(\xi,v) \sqrt{M(v)} \, \mathrm{d}v \right| \leq C\delta|\xi|.
\end{equation}
Combining \eqref{2.12} and \eqref{2.13}, and applying Plancherel's theorem, one obtains
\begin{equation}\label{2.14}
\begin{aligned}
\|\Phi_0\|^2_{L^2_x} &= \int_{\mathbb{R}^3} \frac{1}{|\xi|^4} \left| \int_{\mathbb{R}^3_v} \hat{f}_{2,0}(\xi, v) \sqrt{M(v)} \, \mathrm{d}v \right|^2 \mathrm{d}\xi \\[2mm]
&= \int_{|\xi| \leq 1} \frac{1}{|\xi|^4} \left| \int_{\mathbb{R}^3_v} \hat{f}_{2,0}(\xi, v) \sqrt{M(v)} \, \mathrm{d}v \right|^2 \mathrm{d}\xi + \int_{|\xi| > 1} \frac{1}{|\xi|^4} \left| \int_{\mathbb{R}^3_v} \hat{f}_{2,0}(\xi, v) \sqrt{M(v)} \, \mathrm{d}v \right|^2 \mathrm{d}\xi \\[2mm]
&\leq C\delta^2 \int_{|\xi| \leq 1} \frac{1}{|\xi|^2} \, \mathrm{d}\xi + C \int_{|\xi| > 1} \|\hat{f}_{2,0}(\xi, \cdot)\|^2_{L^2_v} \, \mathrm{d}\xi \\[2mm]
&\leq C\delta^2.
\end{aligned}
\end{equation}
Similarly, we can estimate \(\nabla_x \Phi_0\) as
\begin{equation}\label{2.15}
\begin{aligned}
\|\nabla_x \Phi_0\|^2_{L^2_x} &= \int_{\mathbb{R}^3} \frac{1}{|\xi|^2} \left| \int_{\mathbb{R}^3_v} \hat{f}_{2,0}(\xi, v) \sqrt{M(v)} \, \mathrm{d}v \right|^2 \mathrm{d}\xi \\
&\leq C\delta^2 \int_{|\xi| \leq 1} 1 \, \mathrm{d}\xi + C \int_{|\xi| > 1} \|\hat{f}_{2,0}(\xi, \cdot)\|^2_{L^2_v} \, \mathrm{d}\xi \\
&\leq C\delta^2.
\end{aligned}
\end{equation}
Therefore,
\begin{equation}\label{2.16}
\|\Phi_0\|_{L^2_x} + \|\nabla_x \Phi_0\|_{L^2_x} \leq C\delta.
\end{equation}
On the other hand, the Newtonian representation of the Poisson equation yields
\[
\Phi_0(x) = -\frac{1}{4\pi} \int_{\mathbb{R}^3} \frac{1}{|x-y|} \left( \int_{\mathbb{R}^3_v} f_{2,0}(y,v) \sqrt{M(v)} \, \mathrm{d}v \right) \mathrm{d}y.
\]
Splitting the integral into \(|x-y| \leq 1\) and \(|x-y| > 1\), and using the assumptions on \(f_{2,0}\), we obtain
\begin{equation}\label{2.17}
\|\Phi_0\|_{L^\infty_x} \leq C\delta.
\end{equation}
Thus \eqref{2.10} follows.

For \(R > 0\), let \(\omega_R(x) = \min\{|x|, R\}\). Multiplying the Poisson equation by \(\omega_R \Phi_0\) and integrating by parts yield
\begin{equation*}
\begin{aligned}
\int_{\mathbb{R}^3} \omega_R |\nabla_x \Phi_0|^2 \, dx &\leq \left| \int_{\mathbb{R}^3} \omega_R \Phi_0 \left( \int_{\mathbb{R}^3_v} f_{2,0}(x,v) \sqrt{M(v)} \, dv \right) dx \right| \\
&\quad + \left| \int_{\mathbb{R}^3} \Phi_0 \nabla_x \omega_R \cdot \nabla_x \Phi_0 \, dx \right| \\
&\leq C \|\Phi_0\|_{L^\infty_x} \int_{\mathbb{R}^3} |x| \|f_{2,0}(x,\cdot)\|_{L^2_v} \, dx + \|\Phi_0\|_{L^2_x} \|\nabla_x \Phi_0\|_{L^2_x} \\
&\leq C \delta^2.
\end{aligned}
\end{equation*}
Since \(\omega_R(x) \to \infty\) as \(R \to \infty\), the monotone convergence theorem gives
\[
\int_{\mathbb{R}^3} |x| |\nabla_x \Phi_0|^2 \, \mathrm{d}x \le C\delta^2.
\]
Combining this estimate with \eqref{2.14}, we obtain
\[
\int_{\mathbb{R}^3} (1 + |x|) |\nabla_x \Phi_0|^2 \, \mathrm{d}x \le C\delta^2.
\]

Since \(\chi_5 \in L^2_v\), it follows that
\begin{equation*}
\begin{aligned}
&\left\| \frac{1}{2} |\nabla_x \Phi_0|^2 \chi_5 \right\|_{L^1_X(L^2_v)} = \frac{1}{2} \|\chi_5\|_{L^2_v} \int_{\mathbb{R}^3} (1 + |x|) |\nabla_x \Phi_0|^2 \, dx \leq C \delta^2, \\
&\left\| \frac{1}{2} |\nabla_x \Phi_0|^2 \chi_5 \right\|_{L^2_{x,v}} \leq C \|\nabla_x \Phi_0\|_{L^\infty_x} \|\nabla_x \Phi_0\|_{L^2_x} \leq C \delta^2.
\end{aligned}
\end{equation*}
This completes the proof.
\end{proof}

\begin{Lemma}\label{L2.6}
Under the assumptions of Theorem \ref{TT1.2}, the \(\Phi\) satisfies
\begin{equation}
\sup_{t \geq 0} \|\Phi(t)\|_{L^2_x} \leq C\delta.
\end{equation}
\end{Lemma}

\begin{proof}
To capture the contribution of the electric field, we introduce a weighted Hilbert space \(L^2_\xi(\mathbb{R}^3)\) for \(\xi \neq 0\) by
\begin{equation}\label{2.19}
L^2_\xi(\mathbb{R}^3) = \left\{ f \in L^2(\mathbb{R}^3) \mid \|f\|_{L_\xi^{2}} = \sqrt{(f, f)_\xi} < \infty \right\}
\end{equation}
with the inner product defined by
\begin{equation}\label{2.20}
\langle f, g\rangle_\xi = \langle f, g\rangle + \frac{1}{|\xi|^2} \langle P_{d}f, P_{d}g\rangle.
\end{equation}
Since \(P_{\mathrm{d}}\) is a self-adjoint projection operator, it follows that \(\langle P_{d}f, P_{d}g\rangle = \langle P_{d}f, g\rangle = \langle f, P_{d}g\rangle\) and
\begin{equation}\label{2.20+}
\langle f, g\rangle_\xi = \langle f, g + \frac{1}{|\xi|^2} P_{d}g \rangle = \langle f + \frac{1}{|\xi|^2} P_{d}f, g \rangle.
\end{equation}

By applying the Duhamel formula to the $\eqref{1.5}_{2}$ and using the exponential decay estimate established in [\citen{b-4}, Theorem 3.11], we have
\begin{equation}\label{2.20++}
\|\hat{f}_2(t, \xi)\|_{L^2_\xi} \leq C e^{-ct} \|\hat{f}_{2,0}(\xi)\|_{L^2_\xi} + C \int_0^t e^{-c(t-\tau)} \|\widehat{G}_2(\tau, \xi)\|_{L^2_\xi}\, \mathrm{d}\tau.
\end{equation}
Since the definition \eqref{2.20+} and
\[
\langle G_2, \sqrt{M} \rangle = 0,
\]
it follows that
\[
\|\widehat{G}_2(\tau, \xi)\|_{L^2_\xi} = \|\widehat{G}_2(\tau, \xi)\|_{L^2_v}.
\]
Multiplying the estimate \eqref{2.20++} by \(|\xi|^{-1}\), taking the \(L^2_\xi\) norm, and applying Minkowski's inequality, we obtain
\begin{equation}\label{2.21}
\begin{aligned}
&\left\{ \int_{\mathbb{R}^3} |\xi|^{-2} \|\hat{f}_2(t, \xi, \cdot)\|^2_{L^2_v} \, \mathrm{d}\xi + \|\Phi(t)\|^2_{L^2_x} \right\}^{1/2} \\[2mm]
&\leq C e^{-ct} \left\{ \int_{\mathbb{R}^3} |\xi|^{-2} \|\hat{f}_{2,0}(\xi, \cdot)\|^2_{L^2_v} \, \mathrm{d}\xi + \|\Phi_0\|^2_{L^2_x} \right\}^{1/2} \\[2mm]
&+ C \int_0^t e^{-c(t-s)} \left( \int_{\mathbb{R}^3} |\xi|^{-2} \|\widehat{G}_2(s, \xi, \cdot)\|^2_{L^2_v} \, \mathrm{d}\xi \right)^{1/2} \mathrm{d}s.
\end{aligned}
\end{equation}
Here we have used the Fourier representation of the Poisson equation
\[
\widehat{\Phi}(t, \xi) = -\frac{1}{|\xi|^2} \left\langle \hat{f}_2(t, \xi, \cdot), \sqrt{M} \right\rangle_v,
\]
which gives
\[
\int_{\mathbb{R}^3} |\xi|^{-4} \left| \left\langle \hat{f}_2(t, \xi, \cdot), \sqrt{M} \right\rangle_v \right|^2 d\xi = \|\Phi(t)\|^2_{L^2_x}.
\]
By the assumptions on the initial data yields
\begin{align*}
\int_{\mathbb{R}^3} |\xi|^{-2} \|\hat{f}_{2,0}(\xi, \cdot)\|^2_{L^2_v} \, \mathrm{d}\xi
&\leq \|\hat{f}_{2,0}\|^2_{L^\infty_\xi(L^2_v)} \int_{|\xi| \leq 1} |\xi|^{-2} \, \mathrm{d}\xi + \int_{|\xi| > 1} \|\hat{f}_{2,0}(\xi, \cdot)\|^2_{L^2_v} \, \mathrm{d}\xi \\[2mm]
&\leq C \left( \|f_{2,0}\|^2_{L^1_x(L^2_v)} + \|f_{2,0}\|^2_{L^2_{x,v}} \right) \leq C\delta^2.
\end{align*}
Together with the estimate \(\|\Phi_0\|_{L^2_x} \leq C\delta\) established in Lemma \ref{L2.5} gives
\begin{equation}\label{2.22}
\left\{ \int_{\mathbb{R}^3} |\xi|^{-2} \|\hat{f}_{2,0}(\xi, \cdot)\|^2_{L^2_v} \, \mathrm{d}\xi + \|\Phi_0\|^2_{L^2_x} \right\}^{1/2} \leq C\delta.
\end{equation}
Similarly, applying the same low-high frequency decomposition to \(G_2\) and using the nonlinear estimates Lemma \ref{L2.4} obtained above, we have
\begin{align*}
\int_{\mathbb{R}^3} |\xi|^{-2} \|\widehat{G}_2(t, \xi, \cdot)\|^2_{L^2_v} \, \mathrm{d}\xi
&\leq \|\widehat{G}_2(t)\|^2_{L^\infty_\xi(L^2_v)} \int_{|\xi| \leq 1} |\xi|^{-2} \, \mathrm{d}\xi + \int_{|\xi| > 1} \|\widehat{G}_2(t, \xi, \cdot)\|^2_{L^2_v} \, \mathrm{d}\xi \\
&\leq C \left( \|G_2(t)\|^2_{L^1_x(L^2_v)} + \|G_2(t)\|^2_{L^2_{x,v}} \right) \\
&\leq C\delta^4.
\end{align*}
Hence, it holds that
\begin{equation}\label{2.23}
\left( \int_{\mathbb{R}^3} |\xi|^{-2} \|\widehat{G}_2(t, \xi, \cdot)\|^2_{L^2_v} \, \mathrm{d}\xi \right)^{1/2} \leq C\delta^2.
\end{equation}
Substituting \eqref{2.22} and \eqref{2.23} into \eqref{2.21} leads to
\begin{align*}
\|\Phi(t)\|_{L^2_x} \leq C\delta e^{-ct} + C\delta^2 \int_0^t e^{-c(t-s)} \, \mathrm{d}s \leq C\delta, \qquad t \geq 0.
\end{align*}
This completes the proof.
\end{proof}

\section{Nonlinear Correction and Asymptotic Analysis}
In this section, we introduce an electric-field energy correction and establish the corresponding nonlinear estimates. We then investigate the large-time behavior of the solution and determine its leading asymptotic profile.
\subsection{Electric-Field-Energy Correction and Nonlinear Estimates}
To capture the contribution of the electric-field-energy to the large-time behavior of \(f_1\), we introduce $\tilde{f}_1 = f_1 + \dfrac{1}{2} |\nabla_x \Phi|^2 \chi_5.$ Since \(L\chi_5 = 0\), we have
\begin{equation}\label{3.1}
(\partial_t + v \cdot \nabla_x - L) \tilde{f}_1 = \widetilde{G}_1,
\end{equation}
where
\begin{equation}\label{3.2}
\begin{aligned}
\widetilde{G}_1 &= \Gamma(f_1, f_1) + \widetilde{S}_E, \\[2mm]
\widetilde{S}_E &= \frac{1}{2}(v \cdot \nabla_x \Phi) f_2 - \nabla_x \Phi \cdot \nabla_v f_2  + \partial_t \left( \frac{1}{2} |\nabla_x \Phi|^2 \right) \chi_5 + v \cdot \nabla_x \left( \frac{1}{2} |\nabla_x \Phi|^2 \right) \chi_5.
\end{aligned}
\end{equation}
The corresponding initial date is
\begin{equation}\label{3.3}
\tilde{f}_1(0, x, v) = f_{1,0}(x, v) + \frac{1}{2} |\nabla_x \Phi_0(x)|^2 \chi_5(v).
\end{equation}
From
\begin{equation}\label{3.4}
\left\langle \chi_5, \sqrt{M} \right\rangle = 0, \quad \left\langle \chi_5, v\sqrt{M} \right\rangle = 0, \quad \left\langle \chi_5, \frac{1}{2}|v|^2\sqrt{M} \right\rangle = 1, \quad \left\langle \chi_5, v_i v_j \sqrt{M} \right\rangle = \frac{2}{3}\delta_{ij},
\end{equation}
it follows that
\begin{equation}\label{3.5}
\left\{
\begin{aligned}
&\left\langle \widetilde{S}_E, \sqrt{M} \right\rangle = 0, \\[2mm]
&\left\langle \widetilde{S}_E, v\sqrt{M} \right\rangle = \nabla_x \cdot \left( \nabla_x \Phi \otimes \nabla_x \Phi - \frac{1}{6} |\nabla_x \Phi|^2 I \right), \\[2mm]
&\left\langle \widetilde{S}_E, \frac{1}{2} |v|^2 \sqrt{M} \right\rangle = \nabla_x \cdot \left[ \Phi \left( \int_{\mathbb{R}^3} v f_2 \sqrt{M} \, dv + \nabla_x \partial_t \Phi \right) \right].
\end{aligned}
\right.
\end{equation}

To exploit the divergence structure of the macroscopic part of the corrected source, we introduce the flux functions
\begin{equation}\label{3.6}
\begin{aligned}
V_i(t, x, v) &= \sum_{\ell=1}^{3} \left( \partial_{x_\ell} \Phi \partial_{x_i} \Phi - \frac{1}{6} |\nabla_x \Phi|^2 \delta_{\ell i} \right) v_\ell \sqrt{M} \\
&\quad + \Phi \left( \int_{\mathbb{R}^3} v_i f_2 \sqrt{M} \, dv + \partial_{x_i} \partial_t \Phi \right) \chi_5, \qquad 1 \leq i \leq 3.
\end{aligned}
\end{equation}

\begin{Lemma}\label{L3.1}
Under the assumptions of Theorem \ref{TT1.2}, the functions \(V_i, 1 \leq i \leq 3\) satisfies
\begin{equation}\label{3.7}
P_0 \widetilde{G}_1 = \sum_{i=1}^{3} \partial_{x_i} V_i, \qquad \sum_{i=1}^{3} \|V_i(t)\|_{L^1_x(L^2_v)} \leq C\delta^2 e^{-ct}, \qquad t \geq 0.
\end{equation}
Moreover, the microscopic part of the nonlinear source satisfies
\begin{equation}\label{3.8}
\left\| P_1 \widetilde{G}_1(t) \right\|_{L^1_x(L^2_v)} + \left\| \widetilde{G}_1(t) \right\|_{L^2_{x,v}} \leq C\delta^2 \left\{ (1+t)^{-3/2} + e^{-ct} \right\}, \quad t \geq 0.
\end{equation}
\end{Lemma}
\begin{proof}
Since $P_0 \Gamma(f_1, f_1) = 0,$ one has
\[
P_0 \widetilde{G}_1 = \sum_{i=1}^{3} \partial_{x_i} V_i.
\]
By applying \eqref{3.4} and the Cauchy-Schwarz inequality, we deduce
\begin{equation}\label{3.9}
\begin{aligned}
\sum_{i=1}^{3} \|V_i(t)\|_{L^1_x(L^2_v)} &\leq C \int_{\mathbb{R}^3_x} |\nabla_x \Phi|^2 \, \mathrm{d}x + C \int_{\mathbb{R}^3_x} |\Phi| \left( \left| \int_{\mathbb{R}^3_v} v f_2 \sqrt{M} \, \mathrm{d}v \right| + |\nabla_x \partial_{t}\Phi| \right) \mathrm{d}x \\[2mm]
&\leq C \|\nabla_x \Phi\|_{L^2_x}^2 + C \|\Phi\|_{L^2_x} \left( \left\| \int_{\mathbb{R}^3_v} v f_2 \sqrt{M} \, \mathrm{d}v \right\|_{L^2_x} + \|\nabla_x \partial_{t}\Phi\|_{L^2_x} \right) \\[2mm]
&\leq C \|\nabla_x \Phi\|_{L^2_x}^2 + C \|\Phi\|_{L^2_x} \left( \|f_2\|_{L^2_{x,v}} + \|\nabla_x \partial_{t}\Phi\|_{L^2_x} \right) \\[2mm]
&\leq C\delta^2 e^{-2ct} + C\delta^2 e^{-ct} \leq C\delta^2 e^{-ct}.
\end{aligned}
\end{equation}
This proves \eqref{3.7}.

It remains to estimate the microscopic and full nonlinear sources. For the collision term, the estimates \eqref{2.7} yields
\begin{equation}\label{3.10}
\|P_1 \Gamma(f_1, f_1)(t)\|_{L^1_x(L^2_v)} + \|\Gamma(f_1, f_1)(t)\|_{L^2_{x,v}} \leq C\delta^2 (1+t)^{-3/2}.
\end{equation}
Set
\[
S_E = \frac{1}{2}(v \cdot \nabla_x \Phi) f_2 - \nabla_x \Phi \cdot \nabla_v f_2.
\]
Then one obtains
\begin{equation}\label{3.11}
\begin{aligned}
\|S_E(t)\|_{L^1_x(L^2_v)} &\leq C \int_{\mathbb{R}^3_x} |\nabla_x \Phi| \left( \|v f_2\|_{L^2_v} + \|\nabla_v f_2\|_{L^2_v} \right) \mathrm{d}x \\[2mm]
&\leq C \|\nabla_x \Phi\|_{L^2_x} \left( \|w f_2\|_{L^2_{x,v}} + \|\nabla_v f_2\|_{L^2_{x,v}} \right) \leq C\delta^2 e^{-ct},
\end{aligned}
\end{equation}
while
\begin{equation}\label{3.12}
\|S_E(t)\|_{L^2_{x,v}} \leq C \|\nabla_x \Phi\|_{L^\infty_x} \left( \|w f_2\|_{L^2_{x,v}} + \|\nabla_v f_2\|_{L^2_{x,v}} \right) \leq C\delta^2 e^{-ct}.
\end{equation}
For the electric-field-energy correction, we have
\[
\partial_t \left( \frac{1}{2} |\nabla_x \Phi|^2 \right) = \nabla_x \Phi \cdot \nabla_x \partial_{t}\Phi,
\qquad
\left| \nabla_x \left( \frac{1}{2} |\nabla_x \Phi|^2 \right) \right| \leq C |\nabla_x \Phi| |\nabla^2_x \Phi|.
\]
Consequently, this yields
\begin{equation}\label{3.13}
\begin{aligned}
&\left\| \partial_t \left( \frac{1}{2} |\nabla_x \Phi|^2 \right) \chi_5 \right\|_{L^1_x(L^2_v)} + \left\| v \cdot \nabla_x \left( \frac{1}{2} |\nabla_x \Phi|^2 \right) \chi_5 \right\|_{L^1_x(L^2_v)} \\[2mm]
&\leq C \int_{\mathbb{R}^3} |\nabla_x \Phi| \left( |\nabla_x \partial_{t}\Phi| + |\nabla^2_x \Phi| \right) \mathrm{d}x \\[2mm]
&\leq C \|\nabla_x \Phi\|_{L^2_x} \left( \|\nabla_x \partial_{t}\Phi\|_{L^2_x} + \|\nabla^2_x \Phi\|_{L^2_x} \right) \\[2mm]
&\leq C \delta^2 e^{-ct}.
\end{aligned}
\end{equation}
Similarly, applying the Sobolev embedding \(H^2_x \hookrightarrow L^\infty_x\) gives
\begin{equation}\label{3.14}
\begin{aligned}
&\left\| \partial_t \left( \frac{1}{2} |\nabla_x \Phi|^2 \right) \chi_5 \right\|_{L^2_{x,v}} + \left\| v \cdot \nabla_x \left( \frac{1}{2} |\nabla_x \Phi|^2 \right) \chi_5 \right\|_{L^2_{x,v}} \\[2mm]
&\leq C \|\nabla_x \Phi\|_{L^\infty_x} \left( \|\nabla_x \partial_{t}\Phi\|_{L^2_x} + \|\nabla^2_x \Phi\|_{L^2_x} \right) \\[2mm]
&\leq C \delta^2 e^{-ct}.
\end{aligned}
\end{equation}
Finally, combining \eqref{3.10}-\eqref{3.14} and utilizing the boundedness of \(P_1\) in \(L^2_v\), one obtains
\[
\|P_1 \widetilde{G}_1(t)\|_{L^1_x(L^2_v)} + \|\widetilde{G}_1(t)\|_{L^2_{x,v}} \leq C\delta^2 \left\{ (1+t)^{-3/2} + e^{-ct} \right\}, \qquad t \geq 0.
\]
This proves \eqref{3.8} and completes the proof.
\end{proof}

\subsection{Semigroup Comparison and Leading Asymptotic Profile}
We first recall the following spectral decomposition of the linearized Boltzmann semigroup, which will be used in the subsequent large-time asymptotic analysis.
\begin{Proposition}[\cite{b-8,b-9}]\label{L3.2}
The semigroup \(S(t, \xi) = e^{t\hat{B}(\xi)}\) with \(\xi = s\omega \in \mathbb{R}^3\) and \(s = |\xi|\) satisfies
\begin{equation}\label{3.15}
S(t, \xi)f = S_1(t, \xi)f + S_2(t, \xi)f, \quad f \in L^2(\mathbb{R}^3_v), \quad t \geq 0,
\end{equation}
where
\begin{equation}\label{3.16}
S_1(t, \xi)f = \sum_{j=-1}^{3} e^{t\lambda_j(s)} (f, \overline{\psi_j(s, \omega)}) \psi_j(s, \omega) \mathbf{1}_{\{|\xi| \leq r_0\}},
\end{equation}
and \(S_2(t, \xi)f := S(t, \xi)f - S_1(t, \xi)f\) satisfying
\begin{equation}\label{3.17}
\|S_2(t, \xi)f\|_{L^2_v} \leq C e^{-\alpha_0 t} \|f\|_{L^2_v}, \quad t \geq 0
\end{equation}
with \(\alpha_0 > 0\) a constant independent of \(\xi\).
\end{Proposition}

\begin{Lemma} \label{L3.3}
For \(0 \leq \tau \leq t\), it holds that
\begin{equation}\label{3.18}
\begin{aligned}
\left\| e^{(t-\tau)B} \widetilde{G}_1(\tau) \right\|_{L^2_{x,v}} &\leq C(1+t-\tau)^{-5/4} \left( \left\| P_1 \widetilde{G}_1(\tau) \right\|_{L^1_x(L^2_v)} + \sum_{i=1}^{3} \|V_i(\tau)\|_{L^1_x(L^2_v)} \right) \\
&\quad + C e^{-c(t-\tau)} \left\| \widetilde{G}_1(\tau) \right\|_{L^2_{x,v}}.
\end{aligned}
\end{equation}
\end{Lemma}

\begin{proof}
By \eqref{3.16}, we have
\begin{equation}\label{3.19}
S_{1}(t-\tau, \xi)\widehat{\widetilde{G}}_1(\tau, \xi) = \sum_{j=-1}^{3} e^{(t-\tau)\lambda_j(s)} \left\langle \widehat{\widetilde{G}}_1(\tau, \xi), \overline{\psi_j(s, \omega)} \right\rangle \psi_j(s, \omega) \mathbf{1}_{\{|\xi| \leq r_0\}}.
\end{equation}
Taking the Fourier transform with respect to \(x\), it follows from \eqref{3.7} that
\begin{equation}\label{3.20}
P_0 \widehat{\widetilde{G}}_1(\tau, \xi) = i \sum_{i=1}^{3} \xi_i \widehat{V}_i(\tau, \xi).
\end{equation}
Based on the Lemma \ref{L1.1}, since \(P_1 \widehat{\widetilde{G}}_1\) is orthogonal to the null space of \(L\), we have
\[
\langle P_1 \widehat{\widetilde{G}}_1(\tau, \xi), \overline{\psi_j(0, \omega)} \rangle = 0.
\]
Together with
\[
\| \psi_j(s, \omega) - \psi_j(0, \omega) \|_{L^2_v} \leq Cs, \qquad s = |\xi|,
\]
this yields, for \(|\xi|\le r_0\),
\begin{equation}\label{3.21}
\begin{aligned}
\left| \left\langle \widehat{\widetilde{G}}_1(\tau, \xi), \overline{\psi_j(s, \omega)} \right\rangle \right| &\leq \left| \left\langle P_0 \widehat{\widetilde{G}}_1, \overline{\psi_j(s, \omega)} \right\rangle \right| + \left| \left\langle P_1 \widehat{\widetilde{G}}_1, \overline{\psi_j(s, \omega)} \right\rangle \right| \\[2mm]
&= \left| \left\langle i \sum_{i=1}^{3} \xi_i \widehat{V}_i, \overline{\psi_j(s, \omega)} \right\rangle \right| + \left| \left\langle P_1 \widehat{\widetilde{G}}_1, \overline{\psi_j(s, \omega) - \psi_j(0, \omega)} \right\rangle \right| \\
&\leq C |\xi| \left( \sum_{i=1}^{3} \| \widehat{V}_i(\tau, \xi) \|_{L^2_v} + \| P_1 \widehat{\widetilde{G}}_1(\tau, \xi) \|_{L^2_v} \right) \\
&\leq C |\xi| \left( \sum_{i=1}^{3} \| V_i(\tau) \|_{L^1_x(L^2_v)} + \| P_1 \widetilde{G}_1(\tau) \|_{L^1_x(L^2_v)} \right).
\end{aligned}
\end{equation}
Since
\[
\mathrm{Re} \, \lambda_j(s) \leq -\beta s^2, \qquad 0 \leq s \leq r_0, \quad \beta>0,
\]
the low frequency part of the semigroup satisfies
\begin{equation}\label{3.22}
\begin{aligned}
&\left \|S_{1}(t-\tau, \xi) \widehat{\widetilde{G}}_1(\tau, \xi) \right\|_{L^2_v} \\[2mm]
&\quad \leq C |\xi| e^{-\beta|\xi|^2(t-\tau)} \left( \| P_1 \widetilde{G}_1(\tau) \|_{L^1_x(L^2_v)} + \sum_{i=1}^{3} \| V_i(\tau) \|_{L^1_x(L^2_v)} \right) \mathbf{1}_{\{|\xi| \leq r_0\}}.
\end{aligned}
\end{equation}
Hence, by Plancherel's theorem and
\[
\int_{|\xi| \leq r_0} |\xi|^2 e^{-2\beta|\xi|^2(t-\tau)} \, \mathrm{d}\xi \leq C(1+t-\tau)^{-5/2},
\]
we obtain
\begin{equation}\label{3.23}
\begin{aligned}
&\left\| \mathcal{F}^{-1} \left[ S_1(t-\tau, \xi) \widehat{\widetilde{G}}_1(\tau, \xi) \right] \right\|_{L^2_{x,v}} \\
&\quad \leq C(1+t-\tau)^{-5/4} \left( \| P_1 \widetilde{G}_1(\tau) \|_{L^1_x(L^2_v)} + \sum_{i=1}^{3} \| V_i(\tau) \|_{L^1_x(L^2_v)} \right).
\end{aligned}
\end{equation}
For the exponentially stable remainder \(S_2\), Proposition \ref{L3.2} gives
\begin{equation}\label{3.24}
\left\| \mathcal{F}^{-1} \left[ S_2(t-\tau, \xi) \widehat{\widetilde{G}}_1(\tau, \xi) \right] \right\|_{L^2_{x,v}} \leq C e^{-\alpha_0(t-\tau)} \| \widetilde{G}_1(\tau) \|_{L^2_{x,v}}.
\end{equation}
Combining \eqref{3.23} and \eqref{3.24}, we conclude that
\begin{equation}\label{3.25}
\begin{aligned}
\left\| e^{(t-\tau)B} \widetilde{G}_1(\tau) \right\|_{L^2_{x,v}} &\leq C(1+t-\tau)^{-5/4} \left( \| P_1 \widetilde{G}_1(\tau) \|_{L^1_x(L^2_v)} + \sum_{i=1}^{3} \| V_i(\tau) \|_{L^1_x(L^2_v)} \right) \\
&\quad + C e^{-\alpha_0(t-\tau)} \| \widetilde{G}_1(\tau) \|_{L^2_{x,v}}.
\end{aligned}
\end{equation}
This completes the proof.
\end{proof}

\begin{Lemma}\label{L3.4}
Under the assumptions of Theorem \ref{TT1.2}, for \(t \geq 0\), it holds that
\begin{equation}\label{3.26}
\left\| f_1(t) - e^{tB} \left( f_{1,0} + \frac{1}{2} |\nabla_x \Phi_0|^2 \chi_5 \right) \right\|_{L^2_{x,v}} \leq C\delta^2 (1+t)^{-5/4}.
\end{equation}
\end{Lemma}

\begin{proof}
By the Duhamel formula applied to the equation for \(\tilde{f}_1\), we have
\begin{equation}\label{3.27}
\tilde{f}_1(t) = e^{tB} \left( f_{1,0} + \frac{1}{2} |\nabla_x \Phi_0|^2 \chi_5 \right) + \int_0^t e^{(t-\tau)B} \widetilde{G}_1(\tau) \, \mathrm{d}\tau, \qquad \widetilde f_{1,0}=f_{1,0}+\frac12|\nabla_x\Phi_0|^2\chi_5.
\end{equation}
Hence, one has
\begin{equation}\label{3.28}
\begin{aligned}
&\left\| \tilde{f}_1(t) - e^{tB} \left( f_{1,0} + \frac{1}{2} |\nabla_x \Phi_0|^2 \chi_5 \right) \right\|_{L^2_{x,v}}  \leq \int_0^t \left\| e^{(t-\tau)B} \widetilde{G}_1(\tau) \right\|_{L^2_{x,v}} \, \mathrm{d}\tau\\[2mm]
&\leq C\delta^2 \left[\int_0^t (1+t-\tau)^{-5/4} ( (1+\tau)^{-3/2} + e^{-c\tau} ) \mathrm{d}\tau + \int_0^t e^{-\alpha_{0}(t-\tau)}( (1+\tau)^{-3/2} + e^{-c\tau} ) \mathrm{d}\tau\right]\\
&\leq C\delta^2 (1+t)^{-5/4}.
\end{aligned}
\end{equation}
Finally, since
\[
\tilde{f}_1 - f_1 = \frac{1}{2} |\nabla_x \Phi|^2 \chi_5,
\]
the exponential decay of the electric field yields
\begin{equation}\label{3.30}
\left\| \frac{1}{2} |\nabla_x \Phi(t)|^2 \chi_5 \right\|_{L^2_{x,v}} \leq C \|\nabla_x \Phi(t)\|_{L^\infty_x} \|\nabla_x \Phi(t)\|_{L^2_x} \leq C\delta^2 e^{-ct}.
\end{equation}
Thus, the \eqref{3.26} holds.
\end{proof}

\begin{Lemma}\label{L3.5}
Assume that $\tilde{f}_{1,0} \in L^2_{x,v} \cap L^1_x(L^2_v)$ and $ \displaystyle{\int_{\mathbb{R}^3}} |x| \left\| P_0 \tilde{f}_{1,0}(x, \cdot) \right\|_{L^2_v} \mathrm{d}x < \infty.$ Then, for \(t \ge 1\), it holds that
\begin{equation}\label{3.31}
\begin{aligned}
&\left\| e^{tB} \tilde{f}_{1,0} - G_{m,p,u}(t) \right\|_{L^2_{x,v}}  \\[2mm]
&\le C t^{-5/4} \Bigg( \left\| \tilde{f}_{1,0} \right\|_{L^2_{x,v}} + \left\| \tilde{f}_{1,0} \right\|_{L^1_x(L^2_v)} + \int_{\mathbb{R}^3} |x| \left\| P_0 \tilde{f}_{1,0}(x, \cdot) \right\|_{L^2_v} \mathrm{d}x \Bigg).
\end{aligned}
\end{equation}
\end{Lemma}

\begin{proof}
By Proposition \ref{3.2}, the low frequency part of the semigroup is given by
\begin{equation}\label{3.32}
\begin{aligned}
S_1(t, \xi) \widehat{\tilde{f}_{1,0}}(\xi) &= \sum_{j=-1}^3 e^{t \lambda_j(s)} \left\langle \widehat{\tilde{f}_{1,0}}(\xi), \overline{\psi_j(s, \omega)} \right\rangle \psi_j(s, \omega)\mathbf{1}_{\{s\leq r_{0}\}}\\[2mm]
&=\sum_{j=-1}^3 e^{t \lambda_j(s)}\left( \left\langle \widehat{\tilde{f}_{1,0}}(\xi), \psi_{j}(0, \omega) \right\rangle \psi_{j}(0, \omega)+sT_{j}(\xi)\widehat{\tilde{f}_{1,0}}\right)\mathbf{1}_{\{s\leq r_{0}\}},
\end{aligned}
\end{equation}
where \(T_j(\xi), -1 \leqslant j \leqslant 3\), is linear operators and \(\|T_j(\xi)\|\) is uniformly bounded for \(|\xi| \leqslant r_0\). By  the inequality \eqref{1.28} and the low frequency expansions of the eigenfunctions in Lemma \ref{L1.1}, we have
\begin{equation}\label{3.33}
\begin{aligned}
&\left\| \left\langle \widehat{\tilde{f}_{1,0}}(\xi), \overline{\psi_j(s, \omega)} \right\rangle \psi_j(s, \omega) - \left\langle \widehat{P_0 \tilde{f}_{1,0}}(0), \overline{\psi_j(0, \omega)} \right\rangle \psi_j(0, \omega) \right\|_{L^2_v} \\
&\leq C \left\| \widehat{P_0 \tilde{f}_{1,0}}(\xi) - \widehat{P_0 \tilde{f}_{1,0}}(0) \right\|_{L^2_v} + Cs \left\| \widehat{\tilde{f}_{1,0}}(\xi) \right\|_{L^2_v} \\
&\leq C \int_{\mathbb{R}^3} \left| e^{-ix \cdot \xi} - 1 \right| \left\| P_0 \tilde{f}_{1,0}(x, \cdot) \right\|_{L^2_v} \, \mathrm{d}x + Cs \left\| \tilde{f}_{1,0} \right\|_{L^1_x(L^2_v)} \\
&\leq Cs \left( \int_{\mathbb{R}^3} |x| \left\| P_0 \tilde{f}_{1,0}(x, \cdot) \right\|_{L^2_v} \, \mathrm{d}x + \left\| \tilde{f}_{1,0} \right\|_{L^1_x(L^2_v)} \right).
\end{aligned}
\end{equation}
It follows from \eqref{3.15}-\eqref{3.17} that
\begin{align*}
&S(t, \xi) \widehat{\tilde{f}_{1,0}}(\xi) - \widehat{G}_{m,p,u}(t, \xi) \\[2mm]
&= \sum_{j=-1}^3 e^{t \lambda_j(s)} \Bigg\{ \left\langle \widehat{\tilde{f}_{1,0}}(\xi), \overline{\psi_j(s, \omega)} \right\rangle \psi_j(s, \omega) - \left\langle\widehat{P_0 \tilde{f}_{1,0}}(0), \overline{\psi_j(0, \omega)} \right\rangle \psi_j(0, \omega) \Bigg\}\mathbf{1}_{\{s \le r_0\}} \\[2mm]
&+ \sum_{j=-1}^3 \left( e^{t \lambda_j(s)} - e^{t \lambda_j^{(2)}(s)} \right) \left\langle \widehat{P_0 \tilde{f}_{1,0}}(0), \overline{\psi_j(0, \omega)} \right\rangle \psi_j(0, \omega) \mathbf{1}_{\{s \le r_0\}}\\
&-\sum_{j=-1}^3 e^{t \lambda_j^{(2)}(s)} \left\langle \widehat{P_0 \tilde{f}_{1,0}}(0), \overline{\psi_j(0, \omega)} \right\rangle \psi_j(0, \omega)\mathbf{1}_{\{s > r_0\}} + S_2(t, \xi) \widehat{\tilde{f}_{1,0}}(\xi)\\[2mm]
&=: I_1 + I_2 + I_3 + I_4.
\end{align*}
For \(I_1\), it follows from \eqref{3.33} that
\begin{equation}\label{3.35}
\begin{aligned}
\left\| I_1 \right\|_{L^2_{\xi,v}} &\le C \left( \int_{\mathbb{R}^3} |x| \left\| P_0 \tilde{f}_{1,0}(x, \cdot) \right\|_{L^2_v} \, \mathrm{d}x + \left\| \tilde{f}_{1,0} \right\|_{L^1_x(L^2_v)} \right) \left( \int_{|\xi| \le r_0} |\xi|^2 e^{-2\beta|\xi|^2 t} \mathrm{d}\xi \right)^{1/2} \\
&\le C t^{-5/4} \left( \int_{\mathbb{R}^3} |x| \left\| P_0 \tilde{f}_{1,0}(x, \cdot) \right\|_{L^2_v} \, \mathrm{d}x + \left\| \tilde{f}_{1,0} \right\|_{L^1_x(L^2_v)} \right).
\end{aligned}
\end{equation}
Turning to \(I_2\), we observe from
\begin{equation}\label{3.36}
\begin{aligned}
\left| e^{t \lambda_j(s)} - e^{t \lambda_j^{(2)}(s)} \right| &= \left| t \left( \lambda_j(s) - \lambda_j^{(2)}(s) \right) \int_0^1 e^{t [\theta \lambda_j(s) + (1-\theta) \lambda_j^{(2)}(s)]} \mathrm{d}\theta \right| \\[2mm]
&\le C t s^3 e^{-\beta s^2 t},
\end{aligned}
\end{equation}
that
\begin{equation}\label{3.37}
\begin{aligned}
\|I_2\|_{L^2_{\xi,v}} &\leq Ct \left\| \widehat{P_0 \tilde{f}_{1,0}}(0) \right\|_{L^2_v} \left( \int_{|\xi| \leq r_0} |\xi|^6 e^{-2\beta|\xi|^2 t} \, \mathrm{d}\xi \right)^{1/2} \\
&\leq Ct \|\tilde{f}_{1,0}\|_{L^1_x(L^2_v)} \left( \int_{|\xi| \leq r_0} |\xi|^6 e^{-2\beta|\xi|^2 t} \, \mathrm{d}\xi \right)^{1/2} \\
&\leq Ct^{-5/4} \|\tilde{f}_{1,0}\|_{L^1_x(L^2_v)}.
\end{aligned}
\end{equation}
For $I_{3}$, it holds that
\begin{equation}\label{3.38}
\begin{aligned}
\left\| I_3 \right\|_{L^2_{\xi,v}} &\le C \left\| \widehat{P_0 \tilde{f}_{1,0}}(0) \right\|_{L^2_v} \left( \int_{|\xi| > r_0} e^{-2\beta|\xi|^2 t} \mathrm{d}\xi \right)^{1/2} \\
&\le C e^{-c t} \left\| \tilde{f}_{1,0} \right\|_{L^1_x(L^2_v)}.
\end{aligned}
\end{equation}
For \(I_4\), the estimate \eqref{3.17} yields
\begin{equation}\label{3.39}
\left\| I_4 \right\|_{L^2_{\xi,v}} \le C e^{-\alpha_0 t} \left\| \tilde{f}_{1,0} \right\|_{L^2_{x,v}}.
\end{equation}
Combining \eqref{3.35}, \eqref{3.37}-\eqref{3.39}, we conclude that
\[
\begin{aligned}
&\left\| e^{tB} \tilde{f}_{1,0} - G_{m,p,u}(t) \right\|_{L^2_{x,v}} \\[2mm]
&\le C t^{-5/4} \Bigg( \left\| \tilde{f}_{1,0} \right\|_{L^2_{x,v}} + \left\| \tilde{f}_{1,0} \right\|_{L^1_x(L^2_v)} + \int_{\mathbb{R}^3} |x| \left\| P_0 \tilde{f}_{1,0}(x, \cdot) \right\|_{L^2_v} \mathrm{d}x \Bigg), \quad t \ge 1.
\end{aligned}
\]
This completes the proof.
\end{proof}

\no\textbf{Proof of Theorem \ref{TT1.2}.}
Lemma \ref{L3.4} ensures that \eqref{1.22} holds. By the assumptions of Theorem \ref{TT1.2} and Lemma \ref{L2.5}, one obtains
\[
\|f_{1,0}\|_{L^2_{x,v}} + \|f_{1,0}\|_{L^1_X(L^2_v)} \leq C\delta
\]
and
\[
\left\| \frac{1}{2} |\nabla_x \Phi_0|^2 \chi_5 \right\|_{L^1_X(L^2_v)} + \left\| \frac{1}{2} |\nabla_x \Phi_0|^2 \chi_5 \right\|_{L^2_{x,v}} \leq C\delta^2.
\]
Consequently, it holds
\[
\|\tilde{f}_{1,0}\|_{L^2_{x,v}} + \|\tilde{f}_{1,0}\|_{L^1_X(L^2_v)} \leq C(\delta + \delta^2) \leq C\delta.
\]
Since
\begin{align*}
\int_{\mathbb{R}^3} |x| \|P_0 \tilde{f}_{1,0}(x, \cdot)\|_{L^2_v} \, \mathrm{d}x \leq \int_{\mathbb{R}^3} |x| \|\tilde{f}_{1,0}(x, \cdot)\|_{L^2_v} \, \mathrm{d}x \leq C \|\tilde{f}_{1,0}\|_{L^1_X(L^2_v)} \leq C\delta,
\end{align*}
the hypotheses of Lemma \ref{L3.5} are fulfilled. For \(t \geq 1\), this yields
\begin{align*}
\left\| e^{tB} \tilde{f}_{1,0} - G_{m,p,u}(t) \right\|_{L^2_{x,v}} &\leq C t^{-5/4} \left( \|\tilde{f}_{1,0}\|_{L^2_{x,v}} + \|\tilde{f}_{1,0}\|_{L^1_X(L^2_v)} + \int_{\mathbb{R}^3} |x| \|P_0 \tilde{f}_{1,0}(x, \cdot)\|_{L^2_v} \, \mathrm{d}x \right) \\
&\leq C \delta t^{-5/4}.
\end{align*}
Combining this estimate with \eqref{1.22}, we arrive at
\begin{align*}
\|f_1(t) - G_{m,p,u}(t)\|_{L^2_{x,v}} &\leq \|f_1(t) - e^{tB} \tilde{f}_{1,0}\|_{L^2_{x,v}} + \|e^{tB} \tilde{f}_{1,0} - G_{m,p,u}(t)\|_{L^2_{x,v}} \\[2mm]
&\leq C \delta^2 (1+t)^{-5/4} + C \delta t^{-5/4} \\[2mm]
&\leq C \delta (1+t)^{-5/4}, \qquad t \geq 1.
\end{align*}
This establishes \eqref{1.23}.

We next prove \eqref{1.24}. By Proposition \ref{L2.1}, it follows that
\[
\|f_2(t)\|_{H^1_x(L^2_v)} + \|\nabla_x \Phi(t)\|_{H^1_x} \leq C \delta e^{-ct}, \qquad t \geq 0.
\]
Since \(\Delta_x \Phi = \int_{\mathbb{R}^3} f_2(t, x, v) \sqrt{M} \, \mathrm{d}v\), the Cauchy-Schwarz inequality in \(v\) gives
\[
\|\int_{\mathbb{R}^3} f_2(t, x, v) \sqrt{M} \, \mathrm{d}v\|_{H^1_x} \leq C \|f_2(t)\|_{H^1_x(L^2_v)} \leq C \delta e^{-ct}.
\]
Together with the estimate \eqref{2.4}, we deduce
\[
\|\nabla_x \Phi(t)\|_{H^2_x} \leq C \left( \|\nabla_x \Phi(t)\|_{L^2_x} + \|\int_{\mathbb{R}^3} f_2(t, x, v) \sqrt{M} \, \mathrm{d}v\|_{H^1_x} \right) \leq C \delta e^{-ct}.
\]
Furthermore, taking the \(L_v^2\) inner product of the \(f_2\) equation with \(\sqrt M\), and using the collision invariance together with integration by parts in \(v\), we obtain
\[
\partial_t \left(\int_{\mathbb{R}^3} f_2(t, x, v) \sqrt{M} \, \mathrm{d}v\right) + \nabla_x \cdot \left( \int_{\mathbb{R}^3} v f_2(t, x, v) \sqrt{M} \, \mathrm{d}v \right) = 0.
\]
Therefore, it holds that
\[
\nabla_x \partial_t \Phi = -\nabla_x \Delta_x^{-1} \nabla_x \cdot \left( \int_{\mathbb{R}^3} v f_2(t, x, v) \sqrt{M} \, \mathrm{d}v \right).
\]
It then follows that
\[
\|\nabla_x \partial_t \Phi(t)\|_{L^2_x} \leq C \left\| \int_{\mathbb{R}^3} v f_2(t, x, v) \sqrt{M} \, \mathrm{d}v \right\|_{L^2_x} \leq C \|f_2(t)\|_{L^2_{x,v}} \leq C\delta e^{-ct}.
\]
Combining the above estimates, we conclude
\[
\|f_2(t)\|_{H^1_x(L^2_v)} + \|\nabla_x \Phi(t)\|_{H^2_x} + \|\nabla_x \partial_t \Phi(t)\|_{L^2_x} \leq C\delta e^{-ct}, \qquad t \geq 0,
\]
which proves \eqref{1.24}.

Finally, Lemma \ref{L2.6} directly yields
\[
\sup_{t \geq 0} \|\Phi(t)\|_{L^2_x} \leq C \delta,
\]
and hence \eqref{1.25} follows. The proof is complete.

\section{Exact Asymptotic Behavior and Cancellation}
In this section, we establish the exact large-time asymptotic behavior of the neutral component. Based on the explicit structure of the leading profile, we derive its exact asymptotic amplitude and characterize the condition under which the leading term vanishes. Define
\begin{equation*}
q_h = \frac{|v|^2 - 5}{\sqrt{10}} \sqrt{M}, \qquad q_\pm(\omega) = \left( \frac{|v|^2}{\sqrt{30}} \mp\frac{v \cdot \omega}{\sqrt{2}} \right) \sqrt{M},
\end{equation*}
\begin{equation*}
a_h = \frac{2u - 5m}{\sqrt{10}}, \qquad a_\pm(\omega) = \sqrt{\frac{2}{15}}u \mp \frac{p \cdot \omega}{\sqrt{2}}.
\end{equation*}
From
\begin{align*}
\left\langle \widehat{P_0 \tilde{f}_{1,0}}(0), \psi_0(0, \omega) \right\rangle \psi_0(0, \omega) &=(2\pi)^{-3/2} a_h q_h, \\
\left\langle \widehat{P_0 \tilde{f}_{1,0}}(0), \psi_{\pm 1}(0, \omega) \right\rangle \psi_{\pm 1}(0, \omega) &= (2\pi)^{-3/2} a_{\pm}(\omega) q_{\pm}(\omega), \\
\sum_{j=2}^{3} \left\langle \widehat{P_0 \tilde{f}_{1,0}}(0), \psi_j(0, \omega) \right\rangle \psi_j(0, \omega) &= (2\pi)^{-3/2} [p - (p \cdot \omega)\omega] \cdot v \sqrt{M},
\end{align*}
the Fourier transform of \(G_{m,p,u}\) can be written explicitly as
\begin{equation}\label{4.1}
\begin{aligned}
\widehat{G}_{m,p,u}(t, s, \omega) &= (2\pi)^{-3/2} \left[e^{-a_0 s^2 t} a_h q_h + e^{-a_1 s^2 t} \left(e^{i \sqrt{\frac{5}{3}} s t} a_+(\omega) q_+(\omega) + e^{-i \sqrt{\frac{5}{3}} s t} a_-(\omega) q_-(\omega) \right)\right. \\
&\left.\quad + e^{-a_2 s^2 t} [p - (p \cdot \omega)\omega] \cdot v \sqrt{M}\right].
\end{aligned}
\end{equation}

\no\textbf{Proof of Theorem \ref{T1.3}.}
For each fixed \(\omega \in \mathbb{S}^2\), the heat, acoustic and shear modes in the representation of \(G_{m,p,u}\) are mutually orthogonal in \(L^2_v\). Consequently, we obtain
\begin{align*}
&\|G_{m,p,u}(t)\|^2_{L^2_{x,v}} = \int_{\mathbb{R}^3} \|\widehat{G}_{m,p,u}(t, \xi, \cdot)\|^2_{L^2_v} \, \mathrm{d}\xi \\[2mm]
&= (2\pi)^{-3} \int_{\mathbb{R}^3} \left[ e^{-2a_0|\xi|^2 t} |a_h|^2 + e^{-2a_1|\xi|^2 t} \left( |a_+(\omega)|^2 + |a_-(\omega)|^2 \right) + e^{-2a_2|\xi|^2 t} |p - (p \cdot \omega)\omega|^2 \right] \mathrm{d}\xi \\[2mm]
&= (2\pi)^{-3} \int_{\mathbb{R}^3} \left[ \frac{(2u - 5m)^2}{10} e^{-2a_0|\xi|^2 t} + \left( \frac{4u^2}{15} + (p \cdot \omega)^2 \right) e^{-2a_1|\xi|^2 t} + \left( |p|^2 - (p \cdot \omega)^2 \right) e^{-2a_2|\xi|^2 t} \right] \mathrm{d}\xi \\[2mm]
&= \frac{(2u - 5m)^2}{10} (8\pi a_0 t)^{-3/2} + \left( \frac{4u^2}{15} + \frac{|p|^2}{3} \right) (8\pi a_1 t)^{-3/2} + \frac{2|p|^2}{3} (8\pi a_2 t)^{-3/2} \\[2mm]
&= t^{-3/2} \mathcal{Q}(m, p, u),
\end{align*}
where
\[\mathcal{Q}(m, p, u)=\frac{(2u - 5m)^2}{10} (8\pi a_0)^{-3/2} + \left( \frac{4u^2}{15} + \frac{|p|^2}{3} \right) (8\pi a_1 )^{-3/2} + \frac{2|p|^2}{3} (8\pi a_2 )^{-3/2}.\]
This yields
\[
t^{3/2} \|G_{m,p,u}(t)\|^2_{L^2_{x,v}} = \mathcal{Q}(m, p, u), \qquad t > 0.
\]
Conversely, Theorem \ref{TT1.2} provides
\[
\|f_1(t) - G_{m,p,u}(t)\|_{L^2_{x,v}} \leq C\delta(1+t)^{-5/4}, \qquad t \geq 1.
\]
Therefore, it holds that
\begin{align*}
\left| t^{3/4} \|f_1(t)\|_{L^2_{x,v}} - \mathcal{Q}(m, p, u)^{1/2} \right| &\leq t^{3/4} \|f_1(t) - G_{m,p,u}(t)\|_{L^2_{x,v}} \\
&\leq C\delta (1+t)^{-1/2},
\end{align*}
and
\[
\lim_{t \to \infty} t^{3/2} \|f_1(t)\|^2_{L^2_{x,v}} = \mathcal{Q}(m, p, u).
\]
It remains to characterize the cancellation of the leading term. Since \(a_0, a_1, a_2 > 0\) and \(\mathcal{Q}(m, p, u)\) is nonnegative, the condition \(\mathcal{Q}(m, p, u) = 0\) yields \(u = p = 0\) from the acoustic contribution and subsequently \(m = 0\) from the heat contribution. If \(m = p = u = 0\), then \(G_{m,p,u} \equiv 0\), and Theorem \ref{TT1.2} gives
\[
\|f_1(t)\|_{L^2_{x,v}} \leq C\delta(1+t)^{-5/4},
\]
which implies
\[
\|f_1(t)\|_{L^2_{x,v}} = o(t^{-3/4}).
\]
The condition
\[
\|f_1(t)\|_{L^2_{x,v}} = o(t^{-3/4})
\]
together with the exact asymptotic relation above gives \(\mathcal{Q}(m, p, u) = 0\), and hence \(m = p = u = 0\). The cancellation statements in Theorem \ref{T1.3} follow. For \((m, p, u) \neq (0, 0, 0)\), one has \(\mathcal{Q}(m, p, u) > 0\), and the exact limit further yields
\[
\|f_1(t)\|_{L^2_{x,v}} = \mathcal{Q}(m, p, u)^{1/2} t^{-3/4} + o(t^{-3/4}).
\]
This completes the proof. \hfill \(\square\)

\no\textbf{Proof of Corollary \ref{C1.4}.}
Applying the Gaussian moment identities for \(M\) yields
\[
\langle q_h, q_h \rangle = 1, \qquad \langle q_{\pm}(\omega), q_h \rangle = 0.
\]
From
\[
\left\langle [p - (p \cdot \omega)\omega] \cdot v \sqrt{M}, q_h \right\rangle = 0,
\]
it follows that
\begin{align*}
\frac{1}{3} \left\langle \widehat{G}_{m,p,u}(t, \xi), (|v|^2 - 5)\sqrt{M} \right\rangle &= \frac{\sqrt{10}}{3} \left\langle \widehat{G}_{m,p,u}(t, \xi), q_h \right\rangle = \frac{\sqrt{10}}{3} (2\pi)^{-3/2} a_h e^{-a_0 s^2 t} \\[2mm]
&= (2\pi)^{-3/2}\frac{2u - 5m}{3} e^{-a_0 s^2 t}.
\end{align*}
Given that
\[
\mathcal{F}_x^{-1} \left((2\pi)^{-3/2} e^{-a_0|\xi|^2 t} \right) = H_{a_0}(t, x) = (4\pi a_0 t)^{-3/2} \exp \left( -\frac{|x|^2}{4a_0 t} \right),
\]
we deduce
\[
\frac{1}{3} \left\langle G_{m,p,u}(t, x), (|v|^2 - 5)\sqrt{M} \right\rangle = \frac{2u - 5m}{3} H_{a_0}(t, x).
\]
Consequently, we obtain
\begin{align*}
&\left\| \frac{1}{3} \left\langle f_1(t, x), (|v|^2 - 5)\sqrt{M} \right\rangle - \frac{2u - 5m}{3} H_{a_0}(t, x) \right\|_{L^2_x} \\
&= \frac{1}{3} \left\| \left\langle f_1(t) - G_{m,p,u}(t), (|v|^2 - 5)\sqrt{M} \right\rangle \right\|_{L^2_x} \\
&\leq C \|f_1(t) - G_{m,p,u}(t)\|_{L^2_{x,v}} \\
&\leq C\delta(1+t)^{-5/4}, \qquad t \geq 1,
\end{align*}
where the last inequality follows from Theorem \ref{TT1.2}. This completes the proof. \hfill \(\square\)

\vspace{1em}
\noindent\textbf{Disclosure of AI assistance.}
During the preparation of this manuscript, the author had useful
discussions with OpenAI's ChatGPT and Google's Gemini, and used
them to assist with language polishing and checking auxiliary
calculations. The author takes full responsibility for all proofs,
as well as the accuracy, originality, and integrity of the entire paper.

\end{document}